\documentclass[11pt,a4paper]{scrartcl}
\usepackage[british]{babel}
\usepackage{mystyle-koma-enhanced}
\usepackage{needspace}
\declaretheorem[style=mystyleplain,name=Theorem]{maintheorem}

\declaretheorem[style=mystyleplain,name=Corollary,numberwithin=maintheorem]{maincorollary}
\AddToHook{env/maintheorem/before}{\Needspace{5\baselineskip}}
\AddToHook{env/maincorollary/before}{\Needspace{5\baselineskip}}
\AddToHook{env/lemma/before}{\Needspace{8\baselineskip}}
\definecolor{sprinkle}{RGB}{26,91,108}
\newcommand{\Z}{\mathbb Z}
\newcommand{\PP}{\mathbb P}
\newcommand{\EE}{\mathbb E}
\newcommand{\eps}{\varepsilon}
\newcommand{\ind}{\mathbf{1}}
\newcommand{\tail}{T}
\newcommand{\Jlow}{\underline{J}}
\newcommand{\setcomp}{^{\mathtt{c}}}
\title{Exterior contact exploration for long-range percolation clusters}
\author{Christian M\"onch}
\date{10 December 2026}
\hypersetup{hypertexnames=false,pdflang={en-GB},pdftitle={Exterior contact exploration for long-range percolation clusters}}
\begin{document}
\maketitle
\begin{abstract}
We extend the cluster boundary exploration method developed by Diskin, Easo, Ramanan Radhakrishnan,
Sudakov and Tassion in the context of supercritical sharpness
for nearest-neighbour percolation to long-range edges and finite exterior source clusters. Running the exploration inductively, we derive a finite size criterion for supercriticality, which allows us to show that on transitive
graphs of superlinear growth there exists a percolating finite cutoff at
every strictly supercritical intensity for every invariant summable connection kernel
with connected support. We also consider locally converging pairs of host and connection kernel.
If the host graphs are of superlinear growth,
a single finite cutoff percolates on eventually all of them. In particular, this gives a new short proof of the Easo--Hutchcroft locality theorem
for Bernoulli bond percolation on transitive graphs. We further establish supercritical sharpness in the long-range setting.
\end{abstract}

\section{Introduction and main results}\label{sec:intro}
Consider supercritical nearest-neighbour percolation on an infinite transitive
graph. How costly is it for a large cluster to remain finite? Imagine that
each of its \(b\) boundary edges independently offers a chance \(q\in(0,1)\)
of connecting to infinity. To remain finite, the cluster must miss all
\(b\) chances, an event of probability \((1-q)^b\). Diskin, Easo, Ramanan Radhakrishnan, Sudakov and
Tassion~\cite{derst} develop a boundary exploration scheme that turns this
calculation into a proof of supercritical sharpness. Write \(C_o\) for the
open cluster of the root and \(I(n)\) for the smallest number of boundary
edges of a finite set with at least \(n\) vertices. At each supercritical
retention probability \(p\), they show that
\[
 \PP_p\bigl(n\le |C_o|<\infty\bigr)\le e^{-cI(n)}
 \qquad(n\ge1),
\]
where \(c>0\) depends only on the graph and \(p\).

Their exploration starts from a prescribed finite set. Along a path from its
boundary towards infinity, they find a ball from which two connections are
likely, one back towards the set and one to an infinite exterior cluster.
This is called a \emph{mid-ball}. On one hand, a larger ball makes both connections more likely. On the other hand, each unsuccessful test of a ball reveals information about the exterior, while the
exploration must preserve enough unexamined bonds, so that depletion effects do not destroy independence in the next step completely. Iteration then finds many boundary edges leading to infinite exterior components. For the set to remain a finite cluster, an independent sprinkling must leave all these edges closed.

The goal of this paper is to further develop the mid-ball method into a tool for long-range percolation that allows us to show that at any supercritical intensity already a finite cutoff of the model percolates. At that cutoff an infinite exterior
cluster is precisely what we have yet to find, and we therefore ask a mid-ball
to just reach a \emph{large finite} cluster. This size condition is witnessed by an open tree and each such tree survives some
finite cutoff. The difficulty we need to overcome is to find one cutoff that works \emph{uniformly}
as the target cluster size increases. This uniform control leads to a finite size criterion for supercriticality that allows us to not only establish the truncation property, but also continuity of the percolation threshold under local convergence. In the long-range setting, the cost of missing the exterior targets in a sprinkling depends on their interaction with the finite set, the sum of the retained bond rates between them. This leads to cluster tail-bounds in terms of boundary weight. Once we have found a cutoff that percolates,
we may again use infinite components as targets and obtain the direct long-range counterpart of the supercritical sharpness result given in \cite{derst}.

\subsection{The model}\label{sec:model}
Let \(H=(V,E_H)\) be an infinite connected locally finite \emph{host graph}
with a designated root vertex \(o\). We use \(d_H\) to denote the graph distance in \(H\). For \(x\in V\) and \(r\ge 0\),
write \(B^H_r(x)=\{y\in V:d_H(x,y)\le r\}\) for the closed ball of radius
\(r\) about \(x\). The same notations apply to other graphs. Note that although a ball is formally a vertex set, we occasionally treat it as a graph that inherits all the induced edges from the host.

Next, we choose a symmetric function \(J:V^2\to[0,\infty)\) called the \emph{connection rate kernel}. We assume that there
exists a subgroup \(\Gamma\) of the automorphism group \(\operatorname{Aut}(H)\)
of \(H\) that acts transitively on \(V\) and preserves \(J\).
Fix such a subgroup. For all \(x,y\in V\) and every \(\gamma\in\Gamma\),
we require
\begin{equation}\label{eq:assumptions}
 J(x,x)=0,\qquad J(\gamma x,\gamma y)=J(x,y),
 \qquad M=\sum_{z\in V}J(o,z)<\infty .
\end{equation}
By transitivity, \(M\) is the total rate of bonds incident to each vertex.
We further assume that the positive-rate pairs form a connected graph unless otherwise
specified. On each unordered pair \(\{x,y\}\) run an independent Poisson
process of rate \(J(x,y)\). The percolation intensity \(\beta\ge0\)
parametrises time for these edge processes. A pair is open at intensity
\(\beta\) if its process has had an arrival by time \(\beta\), so its opening
probability is \(1-e^{-\beta J(x,y)}\). The same processes couple the
configurations monotonically in \(\beta\). At \emph{cutoff} \(R\in\mathbb N\cup\{\infty\}\), we
retain only rate pairs at mutual host distance at most \(R\). We denote
\[
 C_{x,R}(\beta)=\text{the open cluster of }x,\quad
 \theta_R(\beta)=\PP(|C_{o,R}(\beta)|=\infty),\quad
 \beta_{\mathsf{c}}(R)=\inf\{\beta\ge0:\theta_R(\beta)>0\}.
\]
Here \(\theta_R(\beta)\) is the \emph{percolation probability} at the root \(o\).
We take \(\inf\varnothing=\infty\) and omit the range subscript for the full model.

The host has \emph{superlinear growth} if \(|B^H_r(o)|/r\) is unbounded.

\begin{remark}[Multigraph-host and weighted-host variants of the model]\label{rem:multigraph-host}
Keeping every Poisson arrival as a separate edge gives a random multigraph.
Merging its parallel edges recovers exactly the open pairs above at every
intensity and cutoff, so the two graphs have the same clusters as vertex sets.
On a multigraph host, independent clocks on parallel edges between \(x\ne y\)
superpose to a single clock of rate \(J(x,y)\) equal to the sum of their
rates. A similar argument applies to weighted variants. Removing loops and
merging parallel edges further leave all host distances unchanged. We may thus w.l.o.g.\ use the underlying simple host. \end{remark}

\subsection{Truncation}
Our first main result is the truncation property for summable kernels on hosts of superlinear growth.

\begin{maintheorem}\label{thm:truncation}
Suppose \(H\) has superlinear growth and \(J\) has connected positive
support and satisfies~\eqref{eq:assumptions}. For every finite
\(\beta>\beta_{\mathsf{c}}\) some finite \(R\) satisfies \(\theta_R(\beta)>0\).
Consequently \(\beta_{\mathsf{c}}(R)\downarrow\beta_{\mathsf{c}}\).
\end{maintheorem}

The truncation problem has a rich history. For nonsummable kernels on
\(\Z^2\), truncation has been proved under various tail assumptions
\cite{ssv,msv,fls,ds,cdl}. In dimensions \(d\ge3\), Friedli and de
Lima~\cite{fl} treated nonsummable interactions along the coordinate axes.
Bäumler~\cite[Theorem~1.1]{baeumler-nonsummable} proved truncation on
\(\Z^d\), \(d\ge3\), for irreducible translation-invariant kernels of
infinite expected degree that are invariant under coordinate reflections.
Hartarsky, Severo and Teixeira~\cite[Theorem~1.6]{hst} settled the
nonsummable case on \(\Z^d\), \(d\ge2\), for translation-invariant
undirected rates whose positive displacements span at least two dimensions.
In our locally finite setting, Meester and Steif~\cite{ms}, adapting the
dynamical renormalisation of Grimmett and Marstrand~\cite{gm}, studied approximation from below in radial
lattice models, including exponential-tail connection rates, with the nearest-neighbour
probability as parameter. Berger~\cite[Theorem~1.8 of the corrected arXiv version]{berger} proved
truncation on \(\Z^d\), \(d\ge2\), for power laws of exponent \(d<s<2d\) using a block renormalisation approach.
Bäumler~\cite[Question~1.2 and Theorem~1.3]{baeumler} refined the Meester--Steif approach and treated irreducible reflection- and permutation-invariant
lattice kernels with \(J(o,x)=O(\|x\|_\infty^{-2d})\). Most recently, Moreno Alonso and
Komjáthy~\cite[Theorem~1.2]{mak} proved truncation on polynomial-growth
hosts of dimension \(d\ge2\) under a lower power bound of exponent
\(d<s<2d\) by devising a non-Euclidean version of Berger's argument. Our Theorem~\ref{thm:truncation} allows every summable kernel
with the stated symmetry and connected support, including on hosts
of exponential growth.

The line graph illustrates the necessity of both geometric assumptions. At finite range,
well-separated cuts of \(\Z\) use disjoint bond sets and each is closed
with positive probability. Closed cuts occur in both directions almost
surely. Yet \(J(0,x)=|x|^{-s}\), \(1<s<2\), percolates at sufficiently
large finite intensity~\cite{ns}. Placing copies on parallel lines in
\(\Z^2\) gives the same obstruction with disconnected support.

On \(\Z^d\), write \(J(z)\) for the rate of the bond from \(x\) to \(x+z\)
in a translation-invariant model. Truncation can be used to characterise continuity of \(\beta_{\mathsf{c}}\) under perturbations of the function \(J\).
\begin{maincorollary}\label{cor:kernel}
For \(d\ge2\), the critical intensity \(\beta_{\mathsf{c}}(J)\) is continuous in the
\(\ell^1(\Z^d)\) norm on the space of summable connection kernels with
\(J(z)=J(-z)\) whose support generates \(\Z^d\).
\end{maincorollary}
To recover truncation from continuity, take
\(J_R(z)=J(z)\ind_{\{d_H(0,z)\le R\}}\). Summability gives
\(J_R\to J\) in \(\ell^1\), and the support of \(J_R\) generates
\(\Z^d\) for all sufficiently large \(R\). Continuity at \(J\) thus
gives \(\beta_{\mathsf{c}}(R)\downarrow\beta_{\mathsf{c}}(J)\).

\subsection{Locality on varying hosts}
We now allow the host graph to vary with the connection kernel.
We say that a sequence \(\bigl((H_i,J_i,o_i)\bigr)_{i\ge1}\)
\emph{converges locally} to \((H,J,o)\)
if, for every integer \(s\ge1\), there is an index \(i_0(s)\) such that
for all \(i\ge i_0(s)\) one can choose graph isomorphisms
\[
 \phi_{i,s}:B^H_{2s}(o)\longrightarrow B^{H_i}_{2s}(o_i),
 \qquad \phi_{i,s}(o)=o_i,
\]
with
\[
 \max_{x,y\in B^H_s(o)}
 \bigl|J_i(\phi_{i,s}(x),\phi_{i,s}(y))-J(x,y)\bigr|
 \longrightarrow0\qquad(i\to\infty).
\]
The maximum runs over all vertex pairs in the inner ball, including
nonadjacent pairs. Since this ball is finite, the condition is
equivalent to convergence of each of its matched kernel values.
The maps may be chosen separately for different radii \(s\). The doubled radius ensures that the maps preserve ambient host
distances between vertices of the inner ball. Indeed, a shortest path
between two vertices in an \(s\)-ball has length at most \(2s\), and
each of its vertices is within \(s\) steps of an endpoint, hence within
\(2s\) of the root. This applies in both hosts.

We write \(M_i,\theta_i,\beta_{\mathsf{c},i}\) for the corresponding full-model
quantities and \(\theta_{i,R}\) for the percolation probability at \(o_i\)
with cutoff \(R\). The \emph{kernel tails}
are the total rates of bonds longer than some fixed threshold incident to a given vertex.
By transitivity these rates are the same at every vertex and are given by
\[
 \tail_i(r)=\sum_{y: d_{H_i}(o_i,y)>r}J_i(o_i,y), \quad r\in\mathbb{N}.
\]

\begin{maintheorem}\label{thm:locality}
Let \(\bigl((H_i,J_i,o_i)\bigr)_{i\ge1}\) converge locally to \((H,J,o)\).
Suppose \((H,J)\) satisfies the assumptions of Theorem~\ref{thm:truncation},
each approximant satisfies
\eqref{eq:assumptions} on its infinite connected locally finite host,
and the hosts eventually have superlinear growth.

\begin{enumerate}[label=\textup{(\roman*)},ref=(\roman*),nosep]
\item\label{it:locality-cutoff} For every finite
\(\beta>\beta_{\mathsf{c}}\) there are \(R_*<\infty\) and \(\zeta>0\) such that
\(\theta_{i,R_*}(\beta)\ge\zeta\) for all sufficiently large \(i\).
In particular, \(\limsup_i\beta_{\mathsf{c},i}\le\beta_{\mathsf{c}}\).

\item\label{it:locality-survival} Let \((\beta_i)_{i\ge1}\) be any sequence of nonnegative intensities with
finite limit \(\beta\), use \(\beta_i\) in \((H_i,J_i)\) and \(\beta\)
in the limit model \((H,J)\).
If \(\beta>\beta_{\mathsf{c}}\),
then \(\liminf_i\theta_i(\beta_i)\ge\theta(\beta)\).

\item\label{it:locality-tight} In the setting of \textup{\ref{it:locality-survival}},
assume additionally that
\begin{equation}\label{eq:tight}
 \lim_{r\to\infty}\limsup_{i\to\infty}\tail_i(r)=0.
\end{equation}
Then we have \(\beta_{\mathsf{c},i}\to\beta_{\mathsf{c}}\). Moreover,
\(\theta_i(\beta_i)\to\theta(\beta)\) whenever \(\beta\ne\beta_{\mathsf{c}}\)
or \(\theta(\beta)=0\).
\end{enumerate}
\end{maintheorem}
We give two proofs of the critical-intensity conclusion of
Theorem~\ref{thm:locality}. Both use the finite-set criterion of
Lemma~\ref{lem:subcritical} for the lower bound under~\eqref{eq:tight}.
For the upper bound, fix \(\beta_{\mathsf{c}}<\beta_0<\beta<\infty\).
The first proof uses Theorem~\ref{thm:truncation} to find a cutoff
that percolates at \(\beta_0\) on the limit host. Representing the rounded
rates by parallel edges, we apply the locality theorem of Easo and
Hutchcroft~\cite[Theorem~1.1]{eh}. At the same cutoff, percolation
then occurs at \(\beta\) on all sufficiently late hosts
(Remark~\ref{rem:rounding}).

The second proof applies the finite-size criterion of Proposition~\ref{prop:start}.
At \(\beta_0\), a fixed ball on the limit host intersects an infinite cluster
with high probability. Each such hit yields a finite open tree of the
prescribed size rooted in the ball. In a sufficiently large window the
probability of finding such a tree satisfies the finite-size criterion, and
local convergence transfers this bound to all sufficiently late hosts.
At a common cutoff, the mid-ball induction then gives a uniform
positive lower bound on their percolation probabilities at \(\beta\).
Section~\ref{sec:direct-transfer} gives the details and the finite-cluster
estimate~\eqref{eq:uniform-local} used to compare \(\theta_i(\beta_i)\) with \(\theta(\beta)\).

This direct proof of Theorem~\ref{thm:locality} is independent of nearest-neighbour
locality. Specialising the theorem to the nearest-neighbour case therefore
gives a new proof of the Easo--Hutchcroft theorem, of which we only state the simple graph version, parallel edges can be treated as discussed in Remark~\ref{rem:multigraph-host}.

\begin{maincorollary}[{Easo and
Hutchcroft~\cite[Theorem~1.1]{eh}}] \label{cor:homogeneous-locality}
Suppose \((H_i)_{i\ge1}\) converges locally to \(H\), where all graphs
are infinite, connected, locally finite and transitive. If
\(p_{\mathsf{c}}(H_i)<1\) for every \(i\), then the critical probabilities for nearest-neighbour
Bernoulli bond
percolation satisfy \(p_{\mathsf{c}}(H_i)\to p_{\mathsf{c}}(H)\).
\end{maincorollary}

Around 2008, Schramm conjectured the locality of \(p_{\mathsf{c}}\) under
the uniform bound \(\sup_i p_{\mathsf{c}}(H_i)<1\)~\cite[Conjecture~1.2]{bnp}, a far-reaching generalisation of
the case of periodic slabs, which follows from the Grimmett--Marstrand
theorem~\cite{gm}. More and more general versions of the conjecture have been proved in recent years, see
\cite{bnp,mt-locality,hutch-locality,hh-locality,cmt-locality}, and the efforts finally culminated in the work of Easo and Hutchcroft.

For long-range models, the same authors~\cite[Remark~1.3]{eh}
observed that earlier estimates yield locality on unimodular transitive
graphs for certain families with uniformly heavy tails. Moreno Alonso
and Komjáthy~\cite[§1.4.1 and Theorems~1.1 and~1.4]{mak} discuss this
observation and study varying hosts with polynomial-growth limits and
power-law kernels. In the present setting, the mass inside each fixed
ball converges and the limiting tail tends to zero. Thus~\eqref{eq:tight}
is equivalent to \(M_i\to M\).

On the Euclidean lattice \(\Z^d\), \(d\ge2\), \(\ell^1\) convergence implies
local convergence and~\eqref{eq:tight}, giving Corollary~\ref{cor:kernel}.
Bäumler~\cite[Definition~1.4, Theorem~1.6 and Corollary~1.7]{baeumler}
proved continuity of the critical intensity and joint continuity of
the percolation probability away from criticality at irreducible \emph{resilient} kernels
invariant under coordinate sign changes and permutations. Resilience
means that some finite cutoff percolates at each \(\beta>\beta_{\mathsf{c}}(J)\),
as Theorem~\ref{thm:truncation} now ensures. Our direct proof of
Corollary~\ref{cor:kernel} requires only the bond symmetry \(J(z)=J(-z)\).

\begin{example}[Escaping mass on the square lattice]\label{ex:locality-tails}
Local convergence can miss a percolating subgraph whose bonds have
lengths tending to infinity. The critical intensity can then be strictly
higher in the limit, even on a fixed host with uniformly bounded \(M_i\).
Condition~\eqref{eq:tight} rules this out by ensuring that, for every
\(\varepsilon>0\), a single radius captures all but \(\varepsilon\) of
the rate at the root for all sufficiently large \(i\).

Fix \(H_i=H=\Z^2\) and take the translation-invariant kernel
\(J(0,z)=a\|z\|_1^{-3}\) for \(z\ne0\),
with \(a\) chosen so that \(\sum_z J(0,z)=1\). Add one unit at each displacement
\(\pm i e_1,\pm i e_2\) to form \(J_i\). The extra pairs are precisely
the distance-\(i\) pairs joined by a unique shortest path, so every host
automorphism preserves \(J_i\). On each fixed ball the rates eventually
agree with \(J\). The total rate at each vertex is \(M_i=5\) for every \(i\), and
the four added rates give \(\tail_i(D)\ge4\) whenever \(i>D\), violating
\eqref{eq:tight}. In the limit model the bond probabilities for extensions from
any endpoint \(x\) sum to at most \(\beta\sum_y J(x,y)=\beta\). Counting
open self-avoiding paths from the root therefore gives
\[
 \EE|C_o(\beta)|\le\sum_{k\ge0}\beta^k=\frac{1}{1-\beta}
 \qquad(0\le\beta<1).
\]
The added rates alone give homogeneous square-lattice percolation on
\(i\Z^2\) with bond probability \(1-e^{-\beta}\). Its bond threshold
is \(1/2\)~\cite{hk}. Thus
\(\beta_{\mathsf{c},i}\le\log 2<1\le\beta_{\mathsf{c}}\).
For any fixed \(\log 2<\beta<1\), the added bonds alone give the same
positive percolation probability at the root for every \(i\), so
\(\inf_i\theta_i(\beta)>0=\theta(\beta)\).
\end{example}
\begin{remark}[Superlinear growth and non-triviality of the percolation phase transition]
Duminil-Copin, Goswami, Raoufi, Severo and Yadin~\cite[Theorem~1.3]{dgrsy}
proved that every locally finite quasi-transitive graph of superlinear
growth has \(p_{\mathsf{c}}<1\), settling another long-standing conjecture, in this case of Benjamini and
Schramm~\cite[Conjecture~2]{bs96}. The proof of Corollary~\ref{cor:homogeneous-locality} in
Section~\ref{sec:locality-conclusion} uses the converse, that \(p_{\mathsf{c}}<1\)
forces superlinear growth, which is much easier to establish: Under linear growth the sphere sizes have bounded
averages, so some \(k<\infty\) bounds the size of infinitely many spheres.
At each such radius \(r\), at most \(k\deg(o)\) edges join the spheres of
radii \(r\) and \(r+1\). These cutsets are disjoint, so at any fixed \(p<1\)
one of them is entirely closed almost surely by independence,  thus forcing \(p_{\mathsf{c}}=1\). In particular, the two directions together show that the superlinear growth assumptions in our main theorems and the (uniform) non-trivality of the percolation phase transition are essentially equivalent geometric conditions on the host(s).
\end{remark}
\subsection{Supercritical sharpness}
We next turn to the original motivation for the exterior exploration method, namely supercritical sharpness. For an infinite locally finite graph \(F\) and a vertex set \(W\subseteq V(F)\),
write \(\partial_F W\) for the set of edges of \(F\) with exactly one endpoint
in \(W\). Set
\[
 I_F(n)=\min_{n\le |W|<\infty}|\partial_F W|.
\]
More generally, for a symmetric nonnegative kernel \(K\), set
\[
 I_K(n)=\inf_{n\le |W|<\infty}\sum_{x\in W, y\notin W}K(x,y).
\]
Recall that \(J_R(x,y)=J(x,y)\ind_{\{d_H(x,y)\le R\}}\), with \(J_\infty=J\).
\begin{maintheorem}\label{thm:volume}
Under the assumptions of Theorem~\ref{thm:truncation}, fix finite
\(\beta>\beta_{\mathsf{c}}\). There are \(A,c>0\) and \(R_0<\infty\) such that,
for every integer \(n\ge1\) and \(R_0\le R\le\infty\),
\[
 \PP\bigl(n\le |C_{o,R}(\beta)|<\infty\bigr)\le A e^{-cI_{J_R}(n)}.
\]
If \(\sum_y d_H(o,y)J(o,y)<\infty\), or if \(H\) is nonamenable, then
there are also \(a,C>0\) such that throughout the same range
\[
 \PP\bigl(n\le |C_{o,R}(\beta)|<\infty\bigr)\ge a e^{-C I_H(n)}.
\]
\end{maintheorem}

We will see in Section~\ref{sec:contacts} that
\(I_{J_R}(n)\ge c I_H(n)\) uniformly for \(R_0\le R\le\infty\).
Under either lower-bound hypothesis, Section~\ref{sec:convergence} gives
the reverse comparison uniformly. For any fixed sufficiently large finite
\(R\), \(J_R\) has finite first length moment and
\(\beta_{\mathsf{c}}(R)<\beta\) by Theorem~\ref{thm:truncation}.
Applying Theorem~\ref{thm:volume} to \(J_R\) at full range then gives
order \(I_H(n)\) for the negative logarithm of the finite-cluster tail,
with constants that may depend on \(R\).

For homogeneous nearest-neighbour percolation on transitive graphs the
upper bound is due to Diskin et al.~\cite[Theorem~1]{derst} and the
matching lower bound to Easo, Severo and Tassion~\cite[Comment~9]{est}.
Here a percolating cutoff supplies exterior targets for all larger cutoffs,
and their interaction with the finite set is measured by the retained rates.
The lower bound uses finite-graph gluing~\cite[Proposition~3]{est} and
the cost of closing long bonds across a finite set.

\begin{maincorollary}\label{cor:density}
Under the assumptions of Theorem~\ref{thm:volume}, set
\(\tail(r)=\sum_{d_H(o,y)>r}J(o,y)\). There are \(0<c_\beta\le C_\beta<\infty\)
such that, for all sufficiently large finite \(R\),
\[
 c_\beta\tail(R)\le\theta(\beta)-\theta_R(\beta)\le C_\beta\tail(R).
\]
\end{maincorollary}
For irreducible resilient displacement kernels on \(\Z^d\), \(d\ge2\),
invariant under signed coordinate permutations, Bäumler's continuity
result~\cite[Corollary~1.7]{baeumler} gives \(\theta_R(\beta)\to\theta(\beta)\)
as \(R\to\infty\) for each fixed \(\beta>\beta_{\mathsf{c}}(J)\).
If the retained cluster \(D=C_{o,R}(\beta)\) is finite and the full cluster
of \(o\) is infinite, an omitted open bond must leave \(D\).
Let \(\mathcal F_R\) be the \(\sigma\)-field generated by the retained graph
at \(\beta\). On \(\{|D|<\infty\}\),
\[
 \PP\bigl(\text{an omitted open bond leaves }D\mid\mathcal F_R\bigr)
 \le \beta|D|\tail(R).
\]
Theorem~\ref{thm:volume} bounds
\(\sum_{k\ge1}k \PP(|D|=k)\) uniformly for \(R\ge R_0\).
For the lower bound one can require the only Poisson arrival at \(o\) to be on
an omitted bond to a vertex that percolates with \(o\) removed. On
\(\Z^d\), \(d\ge2\), with the \(\ell^\infty\) host metric, rates comparable to
\(\|x-y\|_\infty^{-d-s}\) at large distances, \(s>0\), therefore give
a loss of order \(R^{-s}\) in the percolation probability.

For the radius estimate below, we say that the common action of \(\Gamma\)
satisfies the \emph{mass-transport identity} if
\begin{equation}\label{eq:mtp}
 \sum_{y\in V}f(o,y)=\sum_{x\in V}f(x,o)
\end{equation}
for every function \(f:V\times V\to[0,\infty]\) satisfying
\(f(\gamma x,\gamma y)=f(x,y)\) for all \(x,y\in V\) and
\(\gamma\in\Gamma\). Interpreting \(f(x,y)\) as mass sent from \(x\) to
\(y\), this says that the root sends and receives the same total mass.
For a random transport rule invariant in law under \(\Gamma\), take
\(f(x,y)\) to be the expected mass sent from \(x\) to \(y\).

\begin{maincorollary}\label{cor:profiles}
Under the assumptions of Theorem~\ref{thm:volume}, if
\(|B^H_r(o)|\asymp r^d\) with \(d\ge2\), set \(\eta=(d-1)/d\) and
\(U(r)=\sum_y(d_H(o,y)\wedge r)J(o,y)\). Uniformly for \(R_0\le R\le\infty\),
\[
 a\exp[-C n^\eta U(n^{1/d})]
 \le \PP\bigl(n\le |C_{o,R}(\beta)|<\infty\bigr)\le A\exp[-c n^\eta].
\]
On any of the hosts of Theorem~\ref{thm:volume}, suppose the common action
satisfies the mass-transport identity~\eqref{eq:mtp} and that \(\tail(r)>0\),
\(\tail(r/2)\le K\tail(r)\) for all sufficiently large \(r\), with \(K<\infty\).
For the full cluster \(C=C_o(\beta)\) and its radius in \(d_H\),
\[
 \PP(\operatorname{rad}_H C>r, |C|<\infty)\asymp\tail(r).
\]
\end{maincorollary}
On a host of polynomial growth of degree \(d\ge2\), suppose
\(J(x,y)\asymp d_H(x,y)^{-d\alpha}\) uniformly at large distances, with
\(\alpha>1\). For the full model at every finite \(\beta>\beta_{\mathsf{c}}\),
Theorem~\ref{thm:volume} and Corollary~\ref{cor:profiles} give, as \(n\to\infty\),
\[
 -\log\PP\bigl(n\le |C_o(\beta)|<\infty\bigr)\asymp
 \begin{cases}
 n^{2-\alpha},      & 1<\alpha<1+1/d \text{ (weak decay)},\\
 n^\eta\log(2+n),   & \alpha=1+1/d \text{ (marginal case)},\\
 n^\eta,            & \alpha>1+1/d \text{ (strong decay)}.
 \end{cases}
\]
The three probability lower bounds follow from
\(U(r)=\int_0^r\tail(s) ds\) and \(\tail(r)\asymp r^{-d(\alpha-1)}\).
For weak decay, take any set \(W\) of \(N\) vertices. For each
\(x\in W\), the annulus of radii \(N^{1/d}\) and \(L N^{1/d}\) around
\(x\) contains at least \(N\) vertices outside \(W\) for fixed large
\(L\) and all large \(N\). Each pair contributes at least \(cN^{-\alpha}\),
so the cut weighs at least \(cN^{2-\alpha}\) and \(I_J(n)\ge c n^{2-\alpha}\).
At the marginal exponent the matching probability upper bound follows from
\(I_J(n)\ge c n^\eta\log(2+n)\), obtained by summing over dyadic distances
in Section~\ref{sec:convergence}. For strong decay the first length
moment is finite, so the surface order holds uniformly for \(R_0\le R\le\infty\).

In their lattice model Jorritsma, Komjáthy and Mitsche obtained the
strong-decay order under additional high-density or large-range assumptions
and the weak-decay order throughout the supercritical phase. They also
conjectured that the logarithmic factor in their marginal probability lower bound
is sharp~\cite[Theorems~1.2--1.3 and the ensuing discussion]{jkm}. On
polynomial-growth hosts with kernels invariant under all host automorphisms,
Moreno Alonso and Komjáthy obtained the weak-decay order and the marginal probability
lower bound including its logarithm~\cite[Theorems~1.5--1.6]{mak}.
They proved the strong-decay upper bound at sufficiently high
intensity~\cite[Theorem~1.3]{onearm}.

On any host of Theorem~\ref{thm:volume}, the radius estimate uses the
mass-transport identity~\eqref{eq:mtp} and a positive tail satisfying the
stated doubling bound. On polynomial-growth hosts the Følner argument in
Section~\ref{sec:convergence} gives~\eqref{eq:mtp} for the common action.
For the power-law kernels above, the full-model radius tail therefore has order
\(r^{-d(\alpha-1)}\) at every finite \(\beta>\beta_{\mathsf{c}}\).
In their polynomial-growth setting, Moreno Alonso and
Komjáthy~\cite[Theorems~1.2 and~1.8]{onearm} obtained this order at
sufficiently high intensity and, assuming stretched-exponential volume
decay, an upper bound with a polylogarithmic factor at general
supercritical intensity.

\section{How the refined mid-ball method works}\label{sec:method}
Before we give the proofs of our main results, we give a heuristic description of the key parts of the method. Fix a finite cutoff \(R\) and consider a possible finite final cluster
\(S\ni o\) in the retained configuration. Diskin et al.~\cite[Proposition~2.1]{derst}
count edges from \(S\) to infinite exterior components. Here percolation at
cutoff \(R\) is still to be proved. We explore the \emph{base configuration}
(the retained configuration before sprinkling) outside \(S\) and use a first
sprinkling to join base components into targets of size at least \(m\).
Write \(\mathcal T\) for the union of these targets and \(w\) for the total
retained rate of the bonds from \(S\) to \(\mathcal T\). For an independent
sprinkling of duration \(u\),
\[
 \PP\bigl(\text{no sprinkling arrival between }S\text{ and }\mathcal T
          \mid\mathcal T\bigr)=e^{-uw}.
\]

In a finite window \(\Lambda\supseteq S\) inside the host, the growing set \(K\) records the
exterior targets found as described above for the second sprinkling step from \(S\). We may add \(x\)
to \(K\) if we find in \(S\setcomp\) an open tree of at least \(m\) vertices
containing \(x\), or if we find an open path from \(x\) to \(\Lambda\setcomp\). In particular, paths of lenght zero are allowed, so we start with \(K=\Lambda\setcomp\). Additionally,
if we find an open path outside \(S\) from \(x\) to \(y\in K\), they
lie in the same exterior component, so we may add \(x\), too.
Each completed round increases the interaction between \(S\) and \(K\). Also note, that as the windows exhaust the graph, each exterior component of size less
than \(m\) eventually lies inside the window.

We adapt the mid-ball construction of Diskin et al.~\cite[Lemmas~4.1--4.2]{derst}
by choosing its paths and balls on a connected bounded-degree \emph{skeleton} \(G\) with
edge rates at least \(\Jlow>0\). In each round we follow a path to \(K\) in
the skeleton with \(S\) removed, starting at a \(G\)-neighbour of \(S\) in
\(U=(S\cup K)\setcomp\). For a ball \(B\) in this exterior skeleton, let \(X\)
be the union of the components intersecting \(B\) in the full retained base
configuration on \(U\). The \emph{inwards check} asks
whether \(X\) contains a \(G\)-neighbour of \(S\) or has an open bond
to \(S\). The \emph{outwards check} asks whether \(B\) intersects \(K\),
\(X\) has an open bond to \(K\), or \(|X|\ge m\).

We evaluate both checks in an auxiliary base configuration. If a full
radius-\((r-1)\) skeleton ball misses all clusters of size at least
\(m\) with probability at most \(\delta\), the square-root trick in
Lemma~\ref{lem:sprinkling} bounds the smaller failure probability on
each exterior ball of that radius by \(\sqrt\delta\). Take the first
centre along the path where the outwards check satisfies this bound. It is
guaranteed to succeed at \(K\). The inwards check satisfies the bound one step
back, or is guaranteed to succeed at the starting vertex if we stop there. Enlarging the
radius by one covers the smaller ball for each check, so each succeeds
with probability at least \(1-\sqrt\delta\).
Note that the choice of candidate balls is entirely determistic given the exploration history and guarantees a ball on which each check succeeds with probability at least \(1-\sqrt\delta\) without having to reveal any additional edge states.
\begin{figure}[!htbp]
\centering
\begin{tikzpicture}[x=1cm,y=1cm,font=\small,line cap=round,line join=round]
  \path[draw=black!45,fill=black!7]
    (0.03,-.52) .. controls (-.26,.20) and (.03,.90) .. (.70,.88)
    .. controls (1.26,.87) and (1.59,.48) .. (1.43,.04)
    .. controls (1.27,-.32) and (1.58,-.71) .. (1.13,-.90)
    .. controls (.65,-1.04) and (.12,-.91) .. cycle;
  \path[draw=black!45,fill=black!7]
    (8.53,-.90) .. controls (8.24,-.56) and (8.61,-.23) .. (8.45,.16)
    .. controls (8.19,.74) and (8.74,.94) .. (9.30,.91)
    .. controls (10.08,.88) and (10.40,.40) .. (10.26,-.27)
    .. controls (10.16,-.95) and (9.04,-1.14) .. cycle;
  \node at (.68,.02) {$S$};
  \node at (9.42,.02) {old $K$};
  \draw[draw=black!55,dashed] (4.96,.02) ellipse [x radius=1.02,y radius=.89];
  \node[above] at (4.96,.92) {$B$};

  \draw[black!85,dash pattern=on 0pt off 2.8pt,line width=.9pt]
    (1.24,.35) -- (2.76,.17) (1.27,-.31) -- (3.08,-.66);
  \node[above] at (2.21,.40) {$\mathcal{I}_R(S,X)$};
  \draw[line width=.8pt] (2.76,.17) -- (3.44,.61) -- (4.40,.40) -- (4.99,.57)
    (3.44,.61) -- (3.22,.96)
    (3.08,-.66) -- (3.80,-.48) -- (4.76,-.44) -- (5.52,-.23)
      -- (6.22,-.57) -- (6.91,-.22) (6.22,-.57) -- (6.40,-.96);
  \draw[sprinkle,double=white,double distance=.6pt,line width=.6pt]
    (4.40,.40) -- (4.76,-.44) -- (4.99,.57) -- (5.52,-.23);
  \draw[sprinkle,line width=1.3pt]
    (6.91,-.22) to[bend left=12] (8.67,.02);
  \node[anchor=south east,inner sep=1pt] at (8.32,.19) {joining bond};
  \foreach \x/\y in {1.24/.35,1.27/-.31,2.76/.17,3.44/.61,4.40/.40,4.99/.57,
      3.22/.96,3.08/-.66,3.80/-.48,4.76/-.44,5.52/-.23,6.22/-.57,
      6.91/-.22,6.40/-.96,8.67/.02}
    \fill (\x,\y) circle [radius=1.65pt];
\end{tikzpicture}
\caption{The open tree in the mid-ball \(B\) (double lines) joins the
base components forming \(X\). Here a joining bond connects \(X\) to the
old \(K\), so we can add \(X\) even if \(|X|<m\). The interaction between
\(S\) and \(K\) then increases by the total rate of the dotted bonds,
\(\mathcal{I}_R(S,X)=\sum_{x\in S, y\in X}J_R(x,y)\), whatever their
states. In a successful round this sum is at least \(\Jlow\).}
\label{fig:round}
\end{figure}
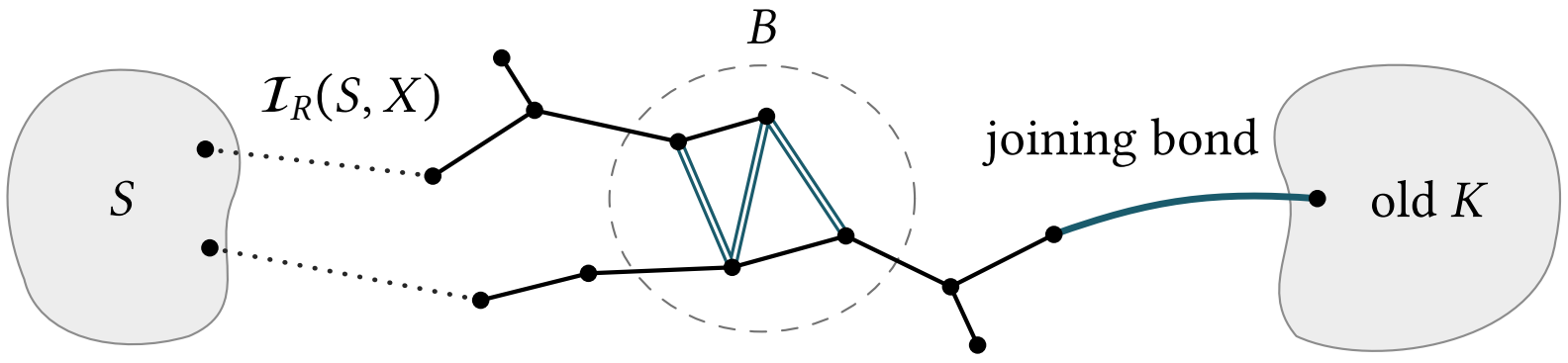

We use the two conditioning orders of Diskin et al.~\cite[§2]{derst},
based on Hutchcroft's cluster-repulsion argument~\cite[Proposition~2.1]{hutch}.
Just before the second sprinkling, we colour each component of size at least
\(m\) in the retained percolation configuration red or blue by an independent
fair coin. For a set of size at least \(n\), let \(w\) be the lower bound
that a successful exploration gives on its interaction with the large exterior
components. We consider the event that the final root cluster is finite,
avoids red, and has interaction at least \(w/2\) with the red vertices.

For a lower bound on its probability, we first condition on \(S\) being the
root cluster after the second sprinkling, with \(n\le |S|<\infty\).
This condition involves only bonds inside \(S\) or across its boundary,
so the exterior retains its distribution. Whenever the interaction between
\(S\) and the large exterior components is at least \(w\), the red
share is at least \(w/2\) with probability at least \(1/2\) by colour
symmetry. A finite \(S\) avoids every earlier infinite component. Our size
threshold also admits components inside \(S\). If there are at most \(k\)
of these, all are blue with probability at least \(2^{-k}\), independently
of the exterior colours, and then \(S\) avoids red.

For an upper bound on the same probability, we first reveal the graph just
before the second sprinkling and its colours. If the root lies outside red,
we explore from it at the final time using only paths outside red. On the
event in question this gives the whole final root cluster. The explored set
must then have interaction at least \(w/2\) with the red vertices, and the
final sprinkling increments on all bonds between the two sets must be zero.
Given the exploration, these
increments retain their independent Poisson laws, so the probability of the
event is at most \(e^{-uw/2}\).

In Lemma~\ref{lem:sprinkling} the same argument applies to the union \(D\)
of final clusters intersecting a fixed finite nonempty set. Write \(E\) for
the corresponding event that \(D\) is finite, avoids red and has interaction
at least \(w/2\) with the red vertices. Let \(N_m(D)\) count the coloured
components in \(D\). Take \(h=\lfloor\rho I_G(n)\rfloor\) and \(w=\Jlow h\),
where \(I_G\) is the edge-isoperimetric profile of \(G\). For each possible
\(D\) with \(n\le |D|<\infty\), the exterior estimate~\eqref{eq:contact}
gives success probability at least \((1-\eps)^h\). Summing over these sets gives
\[
 2^{-k-1}(1-\eps)^h \PP\bigl(n\le |D|<\infty, N_m(D)\le k\bigr)
 \le \PP(E)\le e^{-uw/2}.
\]
Since \(1-\eps=e^{-u\Jlow/4}\), this yields the upper bound
\(A2^k e^{-\lambda I_G(n)}\) in~\eqref{eq:comparison}. The estimate is
uniform over pairs \((m,R)\) for which the cutoff retains the skeleton and
the probability that \(B_{r-1}\) misses every base cluster of size at least
\(m\) satisfies~\eqref{eq:seed}.

Diskin et al.~\cite[§7]{derst} collect mass in growing neighbourhoods at
a fixed supercritical parameter. In Proposition~\ref{prop:start} the
intensity \(\beta_n\) and target size \(m_n\) increase at one fixed cutoff \(R\).
At stage \(n\) we want the skeleton ball \(B_{s(n)}\) of prescribed radius
\(s(n)\) about \(o\) to contain, with probability at least \(1-e^{-n^3}\), a site \(x\) whose
cluster \(C_{x,R}(\beta_n)\) has at least \(m_n\) vertices. This count
includes vertices outside the ball.
Within one application of the mid-ball exploration, all
rounds use the same size target. To prove the estimate for large \(n\),
choose a starting stage \(i<n\) and assume the corresponding estimate
\hyperlink{stage-hypothesis}{\((\mathsf{H}_h)\)} for every \(i\le h<n\).

\emph{First}, with high probability \(B_{s(n)}\) intersects a cluster of at least
\(m_i\) vertices at intensity \(\beta_{i+1}\), cf.\ \eqref{eq:void} below.
Choose any site \(x\) in this intersection.

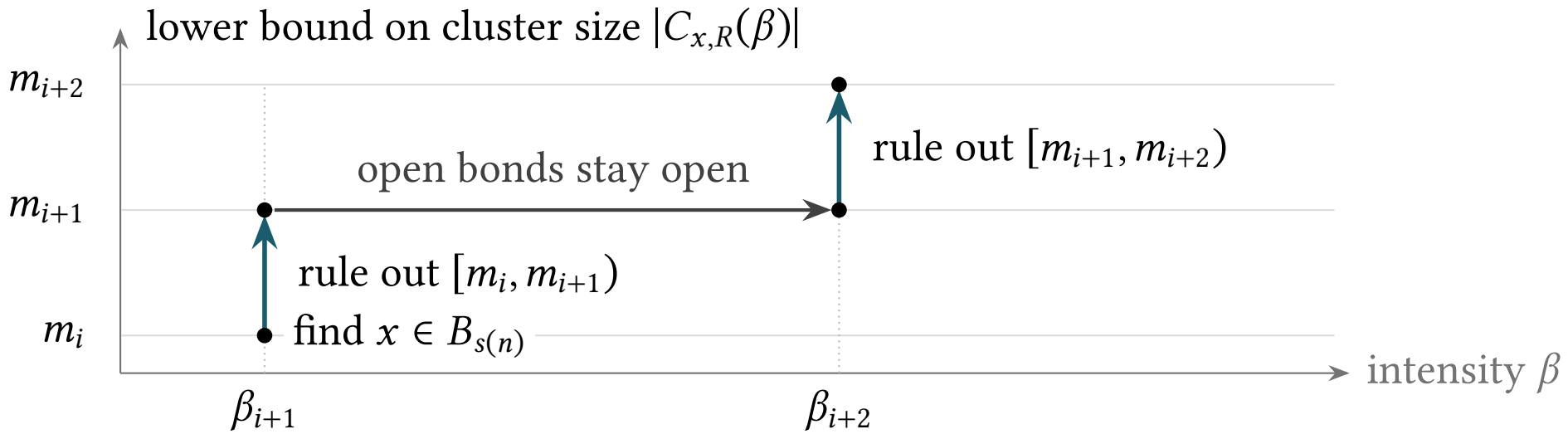
\begin{figure}[!htbp]
\centering
\begin{tikzpicture}[x=1cm,y=1cm,font=\small,>=Stealth,
    level/.style={sprinkle,line width=1.05pt,->},
    carry/.style={black!75,line width=.8pt,->}]
  \foreach \y/\mass in {0/m_i,1/m_{i+1},2/m_{i+2}} {
    \node[anchor=east] at (.03,\y) {$\mass$};
    \draw[black!14] (.18,\y) -- (9.85,\y);
  }
  \draw[black!55,->] (.17,-.30) -- (.17,2.45);
  \node[anchor=west] at (.24,2.44) {lower bound on cluster size $|C_{x,R}(\beta)|$};
  \draw[black!55,->] (.17,-.30) -- (9.97,-.30) node[right] {intensity $\beta$};
  \foreach \x/\stagetime in {1.32/\beta_{i+1},5.90/\beta_{i+2}} {
    \draw[black!28,densely dotted] (\x,-.30) -- (\x,2);
    \node[below] at (\x,-.30) {$\stagetime$};
  }
  \node[anchor=west,fill=white,inner sep=2pt] at (1.47,0) {find $x\in B_{s(n)}$};
  \draw[level] (1.32,.05) -- (1.32,.96);
  \node[anchor=west] at (1.45,.49) {rule out $[m_i,m_{i+1})$};
  \draw[carry] (1.40,1) -- node[midway,above] {open bonds stay open} (5.84,1);
  \draw[level] (5.90,1.05) -- (5.90,1.96);
  \node[anchor=west] at (6.03,1.49) {rule out $[m_{i+1},m_{i+2})$};
  \foreach \x/\y in {1.32/0,1.32/1,5.90/1,5.90/2}
    \fill (\x,\y) circle [radius=1.75pt];
\end{tikzpicture}
\caption{Two successive steps for the same site \(x\) at fixed cutoff \(R\).
When the search succeeds at \(\beta_{i+1}\), it finds \(x\in B_{s(n)}\) with
at least \(m_i\) vertices in its cluster. Each vertical arrow strengthens
the lower bound at the same intensity once the indicated interval of sizes
is ruled out. The horizontal
arrow carries the bound to the next intensity. Repeating these steps gives
at least \(m_n\) vertices at \(\beta_n\).}
\label{fig:propagation}
\end{figure}

\emph{Second}, at this same intensity the cluster size of any fixed site
is unlikely to lie in the interval \([m_i,m_{i+1})\), cf.\ \eqref{eq:loss} below.
A union bound over all sites in \(B_{s(n)}\) and all stages from \(i\) to \(n-1\)
shows that, with high probability, every site avoids the corresponding
size interval at every one of those stages. The site found in the first step then
already has at least \(m_{i+1}\) vertices in its cluster at \(\beta_{i+1}\).
This lower bound persists at \(\beta_{i+2}\), where we can rule out the next
size interval for the same \(x\).
Figure~\ref{fig:propagation} illustrates how this gives
\(|C_{x,R}(\beta_n)|\ge m_n\).

We choose the seed balls by volume to control the cost of opening the
mid-ball trees even on graphs of exponential growth. To start the induction
it suffices that a fixed ball is likely to intersect a cluster of one prescribed
finite size or larger. A tree witnessing that hit can be retained at a
finite cutoff.
\section{Sprinkling between large components}\label{sec:contacts}
We now begin the formal proof by establishing the sprinkling bounds needed for the exterior exploration algorithm. Throughout this section $H$ may have arbitrary growth. We first select the
\emph{skeleton} $G$ described in Section~\ref{sec:method}, a connected graph whose bonds
have uniformly positive rates and bounded host lengths. For each host neighbour of $o$, choose a
finite positive-rate path to it from $o$. Let $G$ consist of all
$\Gamma$-images of edges in these paths, on the vertex set $V$.
The chosen edges have a minimum rate $\Jlow>0$ and a maximum host length
$R_G<\infty$. Both bounds persist under $\Gamma$, and $G$ is transitive
with finite degree $\Delta$. If $L$ is the longest chosen path
length, every host edge has a replacement path in $G$ of length at
most $L$. In particular $G$ is connected and
\[
 d_G(x,y)\le Ld_H(x,y),\qquad d_H(x,y)\le R_G d_G(x,y).
\]
We use this skeleton to choose paths and balls only. The percolation
clusters themselves may use any retained open bond after cutoff. The estimates below apply to
any such invariant skeleton with lower rate bound \(\Jlow\), degree at most
\(\Delta\), and the displayed metric comparisons.

Write $B_r=B^G_r(o)$. Let $\partial_G W$ denote the
skeleton edges with exactly one end in $W\subset V$. We need two boundary quantities
for the proof. For finite nonempty $S\subset V$ and integers $n\ge1$ put
\begin{equation}\label{eq:geometry}
 \kappa(S)=\min_{\substack{W\supseteq S\\ |W|<\infty}}|\partial_G W|,
 \qquad I(n)=\min_{n\le |W|<\infty}|\partial_G W|.
\end{equation}
Deleting fewer than $\kappa(S)$ edges cannot cut \(S\) off from infinity, and also $\kappa(S)\ge I(n)$ whenever $|S|\ge n$.

We further write $C_{S,R}(\beta)=\bigcup_{x\in S}C_{x,R}(\beta)$ and
$L_{m,R}(\beta)=\{x:|C_{x,R}(\beta)|\ge m\}$. Now, keep a finite $R\ge R_G$ fixed and suppress the corresponding subscript in the
cluster notation to avoid notational clutter. For disjoint sets $U,W$ with $U$ finite, their
\emph{retained interaction} is the sum of the bond rates between them at cutoff $R$,
\[
 \mathcal{I}_R(U,W)=\sum_{x\in U} \sum_{\substack{y\in W\\ d_H(x,y)\le R}}J(x,y).
\]
For deterministic $U,W$ and an independent sprinkling of duration $u$,
\[
 \PP\bigl(\text{no sprinkling arrival between }U\text{ and }W\bigr)
 =\exp\bigl[-u\mathcal{I}_R(U,W)\bigr].
\]

The exterior estimate in the next lemma adapts Proposition~2.1 of
Diskin et al.~\cite{derst}. Each successful round increases the interaction
with the exterior targets. A component qualifies as soon as it has $m$ vertices.

\begin{lemma}\label{lem:sprinkling}
For each finite $\bar\beta>0$ there are $A,C>0$ depending only on $\bar\beta,\Jlow,\Delta$
such that the following holds at every finite $R\ge R_G$.
Take $\beta_0>0$, $0<u\le1$, $\beta_1=\beta_0+2u$ and $\beta=\beta_0+3u\le \bar\beta$. For integers
$r\ge2$ and $m\ge1$ suppose the cutoff law satisfies
\begin{equation}\label{eq:seed}
 \PP(B_{r-1}\cap L_m(\beta_0)=\varnothing)\le\exp[-Cu^{-1}\log(2/u)].
\end{equation}
For deterministic finite nonempty $S\subset V$, put $D=C_S(\beta)$ and let
$N_m(D)$ count the components at $\beta_1$ of size at least $m$ contained
in $D$. For integers $n\ge1$ and $k\ge0$,
\begin{equation}\label{eq:comparison}
 \PP\big(n\le |D|<\infty, N_m(D)\le k\big)
 \le A 2^k e^{-\lambda I(n)}
 \text{, where } \lambda=\exp[-C|B_r|\log(2/u)].
\end{equation}
\end{lemma}

\begin{proof}
Let $L_m^S(\beta_1)$ be the vertices in components of size at least $m$ in
the graph induced on $S\setcomp$ at intensity $\beta_1$. Set $1-\eps=e^{-u\Jlow/4}$.
We first show that, for some $\rho>0$
and every integer $1\le h\le\rho\kappa(S)$,
\begin{equation}\label{eq:contact}
 \PP\big(\mathcal{I}_R(S,L_m^S(\beta_1))\ge \Jlow h\big)\ge(1-\eps)^h
 \text{ and }
 -\log\rho\le C_1|B_r|\log(2/u).
\end{equation}
We will use this with $S$ equal to a possible configuration of the final
cluster union. The success probability will be compared with the
cost of keeping the bonds to the large exterior components closed.

\smallskip\noindent\emph{Exploring the exterior.}
The Poisson increments on successive intervals of lengths $\beta_0,u,u,u$
provide independent base, joining, tree and final sprinkling fields. The
first sprinkling of Section~\ref{sec:method}, from $\beta_0$ to
$\beta_1=\beta_0+2u$, thus has two stages. In each exterior round we look
in the tree field for an open spanning tree in a candidate mid-ball and,
if needed, in the joining field for a bond to the current target set
$K$. The second sprinkling of the overview is the single final
increment from $\beta_1$ to $\beta=\beta_1+u$.

We start with a finite window $\Lambda\supseteq S$ and $K=\Lambda\setcomp$.
Call an exterior site $x$ \emph{certified} once the open bonds revealed
so far show that its component in $S\setcomp$ at time $\beta_1$ intersects
$\Lambda\setcomp$ or contains at least $m$ vertices
(Figure~\ref{fig:window-targets}). Each site of the initial $K$ qualifies
by a path of length zero. The unexplored interior
$U=(S\cup K)\setcomp$ is finite and a successful exploration round adds to $K$ a set
$X\subseteq U$ of certified sites with $\mathcal{I}_R(S,X)\ge \Jlow$.

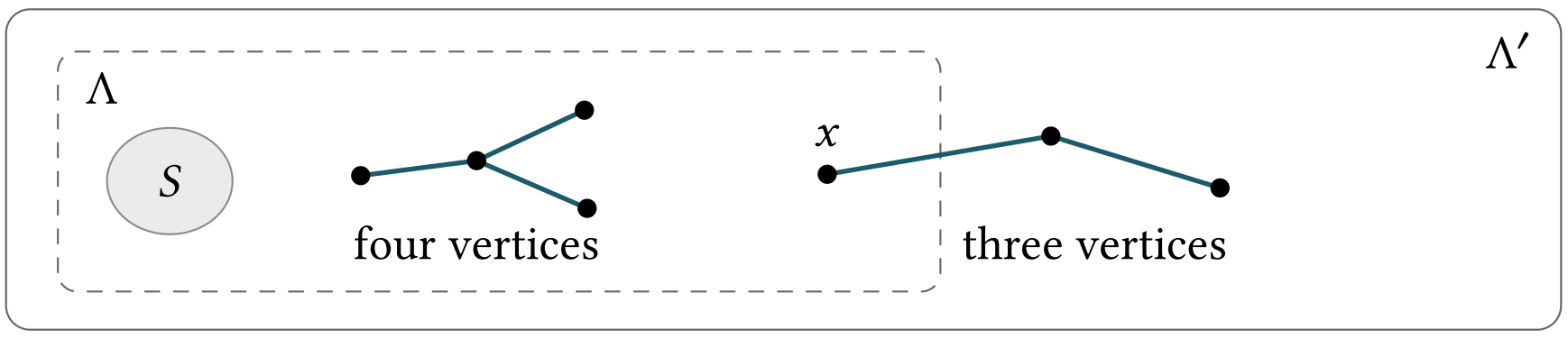
\begin{figure}[!htbp]
\centering
\begin{tikzpicture}[x=1cm,y=1cm,font=\small,line cap=round,line join=round]
  \draw[black!60,rounded corners=5pt] (0,0) rectangle (11.4,2.35);
  \draw[black!60,dashed,rounded corners=4pt] (.38,.28) rectangle (6.85,2.04);
  \node[anchor=north west] at (.45,2.02) {$\Lambda$};
  \node[anchor=north east] at (11.32,2.32) {$\Lambda'$};
  \draw[black!45,fill=black!8] (1.20,1.09) ellipse [x radius=.46,y radius=.39];
  \node at (1.20,1.09) {$S$};
  \draw[sprinkle,line width=1pt] (2.60,1.13) -- (3.45,1.24) -- (4.24,1.61)
    (3.45,1.24) -- (4.26,.89);
  \foreach \x/\y in {2.60/1.13,3.45/1.24,4.24/1.61,4.26/.89}
    \fill (\x,\y) circle [radius=2pt];
  \node at (3.45,.64) {four vertices};
  \draw[sprinkle,line width=1pt] (6.02,1.14) -- (7.66,1.42) -- (8.90,1.04);
  \foreach \x/\y in {6.02/1.14,7.66/1.42,8.90/1.04}
    \fill (\x,\y) circle [radius=2pt];
  \node[above=2pt] at (6.02,1.14) {$x$};
  \node at (7.98,.64) {three vertices};
\end{tikzpicture}
\caption{Two components in $S\setcomp$ at time $\beta_1$, drawn in full for
$m=4$. The four-vertex component qualifies by size in either window.
Revealing the open path from $x$ to $\Lambda\setcomp$ certifies $x$ in
the smaller window. Its three-vertex component lies entirely inside
$\Lambda'$, so $x$ no longer qualifies in the larger window.}
\label{fig:window-targets}
\end{figure}

To choose a ball, we keep $S,K$ fixed and use an auxiliary copy of the
base field. Given a ball $B$ in the intrinsic metric of $G[S\setcomp]$, let
$X$ be the union of components in $U$ that intersect $B\cap U$. Consider
\begin{align*}
 L(B) &= \{X\text{ contains a }G\text{-neighbour of }S\}
               \cup\{X\text{ has an open bond to }S\},\\
 Q(B) &= \{B\cap K\ne\varnothing\}\cup\{|X|\ge m\}
               \cup\{X\text{ has an open bond to }K\}.
\end{align*}
Here $L(B)$ is the inwards check towards $S$ and $Q(B)$ the outwards
check towards $K$.
$X$ is determined by bonds internal to $U$, hence given $X$ the bonds from $X$
to $S$ and $K$ have their original product laws.

Abbreviating the bound in~\eqref{eq:seed} by $\delta=\exp[-Cu^{-1}\log(2/u)]$, we have for each ball $B$ of radius $r-1$ in $G[S\setcomp]$ that
$$\PP(L(B)\cup Q(B))\ge1-\delta.$$ If the full skeleton ball with the same
centre and radius intersects $S$, we may take a shortest skeleton path from the
centre to $S$, and let $v$ be the vertex immediately before the path enters
$S$. The path up to $v$ lies in $S\setcomp$, so $v\in B$. If $v\in U$,
then $v\in B\cap U\subseteq X$, so $X$ contains a $G$-neighbour of $S$
and $L(B)$ holds. If $v\in K$, then $v\in B\cap K$ and $Q(B)$ holds.

Otherwise, the full skeleton ball is disjoint from $S$ and hence must coincide
with $B$. By transitivity and~\eqref{eq:seed}, with probability at least
$1-\delta$ the ball $B$ intersects a cluster of at least $m$ vertices in
the auxiliary base configuration. Choose any vertex $x$ in the intersection
of $B$ with such a cluster. If~$x\in K$, then $B\cap K\ne\varnothing$ and
$Q(B)$ holds. Now, suppose instead that $x\in U$. If the cluster lies in $U$,
it is one of the components in $X$, so $|X|\ge m$ and $Q(B)$ holds.
If the cluster does not lie in $U$, we take an open path from $x$ to a vertex of the cluster outside
$U$. The first bond leaving $U$ starts in the component of $x$ in $U$,
hence in $X$, and ends in $S$ or $K$, giving $L(B)$ or $Q(B)$, respectively.

By Harris's inequality the complements of the increasing events $L(B)$
and $Q(B)$ are positively correlated, so
\[
 \PP\bigl(L(B)\setcomp\bigr) \PP\bigl(Q(B)\setcomp\bigr)
 \le \PP\bigl(L(B)\setcomp\cap Q(B)\setcomp\bigr)\le\delta .
\]
Thus at least one check
succeeds with probability at least $1-\sqrt\delta$.

\smallskip\noindent\emph{Choosing candidate balls.}
We adapt the mid-ball construction of Diskin et al.%
~\cite[Lemmas~4.1--4.2]{derst} to find disjoint balls on which each check
succeeds with high probability. A prescribed spanning tree of an
induced radius-$r$ ball opens in the tree field with probability at least
$s=(1-e^{-u\Jlow})^{|B_r|}$. We set
\[
 \ell=\lceil s^{-1}\log(2/\eps)\rceil,\qquad
 \rho=\big[2(1+\Delta\ell |B_r|^2)\big]^{-1}.
\]
Both $1-e^{-u\Jlow}$ and $\eps$ are at least $c_{\Jlow} u$ for $0<u\le1$.
Taking logarithms gives the bound on $-\log\rho$ in~\eqref{eq:contact},
with $C_1$ depending only on $\Jlow,\Delta$.

In each of at most $h$ rounds we select $\ell$ candidate balls, reserving
their vertices against all later choices. Let $W$ be the union of the
balls reserved so far, including in the present round. Then $|W|\le h\ell |B_r|$.
While $\mathcal{I}_R(S,K)<\Jlow h$, delete from $G$ the edges between $S$ and $K$
and all edges incident to the full radius-$r$ neighbourhood of $W$.
There are fewer than $h$ of the first kind, since each has rate at
least $\Jlow$. Counting both kinds gives
\[
 \#\{\text{deleted edges of }G\}
 \le h+\Delta |B_r|\cdot |W|
 \le h(1+\Delta\ell |B_r|^2)\le\tfrac12\kappa(S).
\]
A residual path therefore runs from $S$ to $K$. Otherwise the union
reachable from $S$ would be a finite superset of $S$ inside $\Lambda$
whose entire boundary had been deleted.

Now, we stop the path on its first visit to $K$ and discard the portion up to
and including its last visit to $S$. The remaining segment starts in
$U$ next to $S$, since direct edges from $S$ to $K$ were deleted, and
ends in $K$. At radius $r-1$ the inwards check is certain at the first
centre and the outwards check at the last. We take the first centre whose
ball $B$ satisfies $\PP(Q(B))\ge1-\sqrt\delta$. If it has a predecessor,
the inwards check there succeeds with probability at least $1-\sqrt\delta$.
Otherwise it is guaranteed to succeed at the chosen centre. Enlarging the radius to $r$
covers the smaller ball for each check (Figure~\ref{fig:candidate-ball}).
By monotonicity each now succeeds
with the required probability. The enlarged ball is disjoint from $W$
because its centre lies outside the deleted neighbourhood. We add all
vertices of this radius-$r$ ball to $W$ and repeat until we have chosen
$\ell$ candidate balls for the round. Note that a fixed enumerations can be used to deterministically resolve all choices. Given the history,
the auxiliary check probabilities determine the choice without further
bond queries in the actual fields.

\begin{figure}[!htbp]
\centering
\begin{tikzpicture}[x=1cm,y=1cm,font=\small,line cap=round,line join=round]
  \foreach \x in {2.65,3.55,4.45,5.35,6.25}
    \draw[black!17,densely dotted] (\x,1.52) -- (\x,-.38);
  \draw[black!70,line width=.7pt] (.85,1.52) -- (7.15,1.52);
  \draw[black!65,densely dotted] (.30,1.52) -- (.85,1.52)
    (7.15,1.52) -- (7.70,1.52);
  \foreach \x in {.85,1.75,2.65,3.55,4.45,5.35,6.25,7.15}
    \fill (\x,1.52) circle [radius=1.8pt];
  \node[above=2pt] at (3.55,1.52) {$v$};
  \node[above=2pt] at (4.45,1.52) {$w$};
  \node[above] at (.80,1.52) {from $S$};
  \node[above] at (7.13,1.52) {towards $K$};

  \draw[black!70,line width=.8pt] (2.65,1.07) -- (2.65,.91) -- (4.45,.91) -- (4.45,1.07);
  \draw[black!70,line width=.8pt] (3.55,.47) -- (3.55,.31) -- (5.35,.31) -- (5.35,.47);
  \draw[sprinkle,line width=1.3pt] (2.65,-.13) -- (2.65,-.31) -- (6.25,-.31) -- (6.25,-.13);
  \node[anchor=east] at (2.25,.95) {$B_{r-1}(v)$};
  \node[anchor=east] at (2.25,.35) {$B_{r-1}(w)$};
  \node[anchor=east] at (2.25,-.25) {$B_r(w)$};
  \node[anchor=west] at (6.67,.95) {inwards check};
  \node[anchor=west] at (6.67,.35) {outwards check};
  \node[anchor=west] at (6.67,-.25) {ball added to $W$};
\end{tikzpicture}
\caption{The brackets show balls in $G[S\setcomp]$, illustrated on a
path for $r=2$. At radius $r-1$, $w$ is the first centre where the
outwards check has probability at least $1-\sqrt\delta$. If $w$ has a
predecessor $v$, the inwards check there has the same lower bound.
The centres are neighbours, so $B_{r-1}(v)\cup B_{r-1}(w)\subseteq B_r(w)$.}
\label{fig:candidate-ball}
\end{figure}
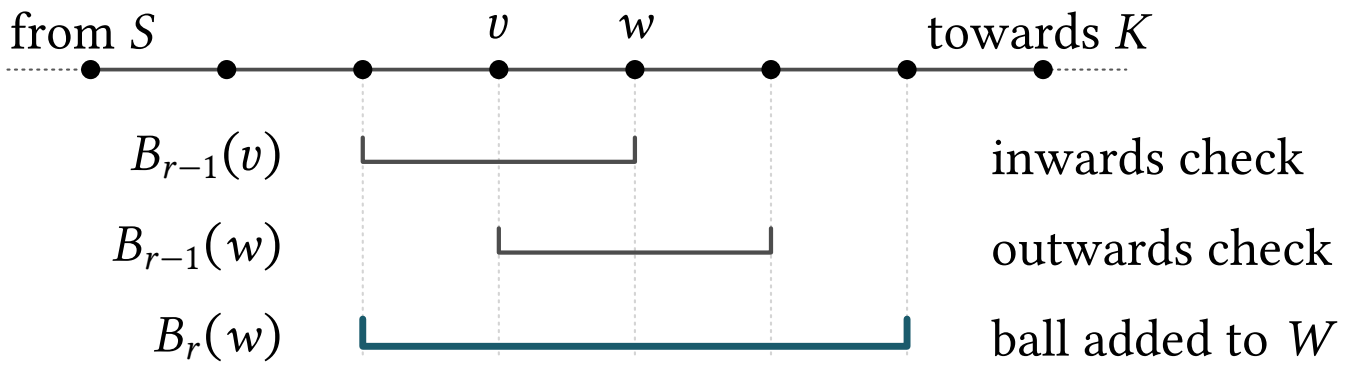

\smallskip\noindent\emph{One round.}
Following the seed exploration in~\cite[Sections~5.4--5.6]{derst},
we screen the prescribed trees and take the first fully open one.
Let $\mathcal F$ denote the history at the start of the round. The prescribed
trees have disjoint edge sets, so
\[
 \PP\bigl(\text{none of the }\ell\text{ trees is fully open}\mid\mathcal F\bigr)
 \le (1-s)^\ell\le\eps/2 .
\]
For the selected ball $B$, we explore
$X$ in the actual base interior. With fresh fields it has the law used
in the auxiliary checks. We verify this freshness after describing the full round.

On $\mathcal{I}_R(S,X)<\Jlow$ there is no skeleton neighbour of $S$ in $X$. Given
such an $X$, the auxiliary inwards check fails with probability
$e^{-\beta_0 \mathcal{I}_R(S,X)}\ge e^{-\beta_0 \Jlow}$. Hence $\PP(\mathcal{I}_R(S,X)<\Jlow)\le e^{\beta_0 \Jlow}\sqrt\delta$.
The conditional failure probability of the auxiliary outwards check is
\[
 Z=\ind_{\{B\cap K=\varnothing, |X|<m\}}e^{-\beta_0 \mathcal{I}_R(X,K)},
 \qquad \EE Z\le\sqrt\delta .
\]
If $B$ intersects $K$, the open tree already connects $X$ to $K$. If
$|X|\ge m$, the exterior component containing $X$ qualifies by size.
Thus the outwards check in the actual round requires an open bond from
$X$ to the old $K$ precisely when $B\cap K=\varnothing$ and $|X|<m$.
In that case, given $X$, the joining field of duration $u$ contains no
such bond with probability $e^{-u\mathcal{I}_R(X,K)}$. The probability
that a joining bond is required and none opens is therefore
$\EE[Z^{u/\beta_0}]$, this is the Poisson version of
the thinning step in~\cite[Lemma~4.3]{derst}. This is at most
$(\sqrt\delta)^{\min(1,u/\beta_0)}$ by concavity if $u\le \beta_0$, and by
$Z^{u/\beta_0}\le Z$ otherwise. Since $\beta_0\le \bar\beta$, $\min(1,u/\beta_0)\ge u\min(1,1/\bar\beta)$.
With $C$ large in~\eqref{eq:seed}, the two failure bounds sum to at most
$\eps/2$. Indeed, they are bounded by $e^{\bar\beta \Jlow}(u/2)^{C/2}$ and
$(u/2)^{C\min(1,1/\bar\beta)/2}$, while $\eps\ge c_{\Jlow} u$.
Including the probability of failing to find an open tree gives
\[
 \PP\bigl(\text{the round fails}\mid\mathcal F\bigr)
 \le (1-s)^\ell+e^{\beta_0\Jlow}\sqrt\delta
      +(\sqrt\delta)^{\min(1,u/\beta_0)}
 \le \eps .
\]

On success add $X$ to $K$. Every base component in $X$ intersects $B$, so
the open tree connects them in $S\setcomp$. If $|X|\ge m$, their union
qualifies by size. Otherwise the tree intersects the old $K$ or a joining
bond reaches it, as in Figure~\ref{fig:round}. Each added vertex is
therefore certified and the interaction between $S$ and $K$ increases by at least $\Jlow$.

To verify the conditional laws, we explore the base interior by querying
only bonds incident to a reached vertex. Every inspected base bond
then touches $X$, and every inspected joining bond runs from $X$ to the
old $K$. After success no such base bond is internal to the new
interior, and the inspected joining bonds have both ends in the new
$K$. All inspected tree bonds lie in reserved balls. Conditional on the
transcript of these deterministic queries, the unread coordinates
retain their independent laws. This applies to the next base interior,
its joining bonds to $K$, and the next candidate trees. The finite
interior and cutoff make each individual round use only finite edge data.

We stop when $\mathcal{I}_R(S,K)\ge \Jlow h$, including at the outset,
or when a round fails. Write $K_h$ for the certified set after $h$ rounds,
keeping it fixed if we stop earlier. At most $h$ successful rounds suffice,
so the conditional success bound gives
\[
 \PP\bigl(\mathcal{I}_R(S,K_h)\ge\Jlow h\bigr)\ge(1-\eps)^h .
\]
Let $T_\Lambda$ be the set of all sites in $S\setcomp$ whose
exterior component at $\beta_1$ intersects $\Lambda\setcomp$ or has at least $m$
vertices. To certify a site is to show from the revealed open bonds that
it belongs to $T_\Lambda$. Every site in $K$ is certified, so
$K\subseteq T_\Lambda$. Along a
finite-window exhaustion, $T_\Lambda\downarrow L_m^S(\beta_1)$ because each
smaller component eventually lies inside the window (Figure~\ref{fig:window-targets}).
Only finitely many retained bonds touch $S$. Thus the events $\mathcal{I}_R(S,T_\Lambda)\ge \Jlow h$
decrease to the corresponding event for $L_m^S(\beta_1)$, proving~\eqref{eq:contact}.

\smallskip\noindent\emph{Comparison by colouring.}
We use the two conditioning orders in Diskin et al.'s proof of
Theorem~2 from Proposition~2.1~\cite[Section~2]{derst}, based on
Hutchcroft's repulsion argument~\cite[Proposition~2.1]{hutch}.
At $\beta_1$, colour each component of size at least $m$ red or blue by an
independent fair coin. For instance, give each vertex an independent
coin, independent of the graph, and use the first vertex of each
component in a fixed enumeration of $V$. This also colours infinite
components. Let $P$ be the red set and put $h=\lfloor\rho I(n)\rfloor$.
We consider the event
\[
 E=\big\{|D|<\infty, D\cap P=\varnothing, \mathcal{I}_R(D,P)\ge \Jlow h/2\big\}.
\]
Figure~\ref{fig:colour-orders} shows which boundary bonds each order reveals.

\begin{figure}[!htbp]
\centering
\begin{tikzpicture}[x=1cm,y=1cm,font=\small,line cap=round,line join=round,
    blue component/.style={draw=blue!55!black,fill=blue!7,line width=.7pt},
    red component/.style={draw=red!55!black,fill=red!8,line width=.7pt}]
  \foreach \panelindex/\panelshift/\setlabel in {1/0/{D_0},2/6.45/{D'}} {
    \begin{scope}[xshift=\panelshift cm]
      \draw[black!55,fill=black!4,rounded corners=5pt]
        (.07,-.12) rectangle (2.70,1.58);
      \node[anchor=north west] at (.17,1.54) {$\setlabel$};
      \draw[line width=1pt] (.62,.65) -- (1.80,.65);
      \fill (.62,.65) circle [radius=2.1pt];
      \node[below=2pt] at (.62,.65) {$S$};
      \draw[black!65] (2.24,.58) -- (4.34,.14);
      \node[fill=white,inner sep=.3pt] at (3.17,.39) {$\times$};
      \ifnum\panelindex=1\relax
        \node at (2.64,2.06) {Condition on $D=D_0$};
        \draw[black!65] (2.24,.74) -- (4.34,1.25);
        \node[fill=white,inner sep=.3pt] at (3.17,.97) {$\times$};
      \else
        \node at (2.64,2.06) {Reveal the colours first};
        \draw[red!55!black,dash pattern=on 0pt off 3pt,line width=1.1pt]
          (2.24,.74) -- (4.34,1.25);
        \node[above=1pt] at (3.36,1.06) {unread};
      \fi
      \draw[blue component] (1.80,.65) ellipse [x radius=.55,y radius=.28];
      \node at (1.80,.65) {blue};
      \draw[red component] (4.80,1.31) ellipse [x radius=.56,y radius=.28];
      \node at (4.80,1.31) {red};
      \draw[blue component] (4.80,.11) ellipse [x radius=.56,y radius=.28];
      \node at (4.80,.11) {blue};
    \end{scope}
  }
\end{tikzpicture}
\caption{Two conditioning orders for $E$, illustrated for a single-site
$S$. Ovals denote large $\beta_1$-components. For the lower bound, fixing
$D=D_0$ forces its boundary bonds to be closed at $\beta$ (crosses).
On $E$ the large components inside $D_0$ are blue. Swapping the exterior
colours exchanges the red and blue shares of the interaction with large
exterior components. For the
upper bound, exploring inside $P\setcomp$ determines $D'$. On $E$, all
unread final increments from $D'$ to $P$ (dotted) must be zero, at
conditional cost $e^{-u\mathcal{I}_R(D',P)}$.}
\label{fig:colour-orders}
\end{figure}
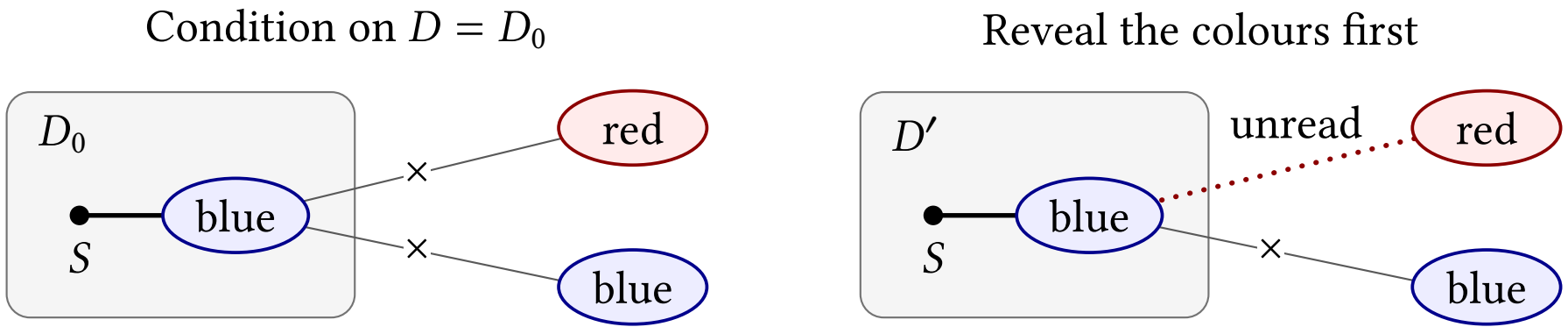

First fix a possible value $D=D_0$ with $n\le |D_0|<\infty$ in~\eqref{eq:comparison}.
Every site of $D_0\supseteq S$ must be reachable from $S$ inside $D_0$
at $\beta$, and its boundary bonds must be closed at $\beta$. Given this,
the bound $N_m(D_0)\le k$ uses only internal bonds at $\beta_1$. The
exterior retains its product law, and its components at $\beta_1$ agree
there with the global ones. The interior needs at most $k$ blue coins,
at conditional probability at least $2^{-k}$. Since
$\kappa(D_0)\ge I(n)$,~\eqref{eq:contact} gives interaction at least
$\Jlow h$ between $D_0$ and the large exterior components with probability
at least $(1-\eps)^h$, also when $h=0$. Given the exterior graph, swapping
all its colours shows that the red components account for at least half
this interaction with probability at least $1/2$. The exterior
coins are independent of the interior colours, so the three lower bounds
multiply given $D=D_0$ and $N_m(D_0)\le k$.

Now reveal the graph at $\beta_1$ and its colours first, then the final
duration-$u$ field inside $P\setcomp$. If $S$ misses $P$, this determines
the union $D'$ reachable from $S$ at $\beta$ within $P\setcomp$. On $E$,
$D'=D$ is finite and $\mathcal{I}_R(D',P)\ge \Jlow h/2$. All final bonds from
$D'$ to $P$ are unread and must stay closed, at conditional cost
at most $e^{-u\Jlow h/2}$. Combining this estimate with the sum of the
conditional lower bounds over $D_0$ gives
\[
 2^{-k-1}(1-\eps)^h \PP\bigl(n\le |D|<\infty, N_m(D)\le k\bigr)
 \le \PP(E)\le e^{-u\Jlow h/2}.
\]
Consequently the probability in~\eqref{eq:comparison} is at most
$2^{k+1}e^{-u\Jlow h/4}$, since
$1-\eps=e^{-u\Jlow/4}$. The floor costs at most $e^{\Jlow/4}$, and the bound
on $\rho$ gives $u\Jlow\rho/4\ge\exp[-C|B_r|\log(2/u)]$ upon increasing
$C$. This proves the lemma with constants uniform in $m$ and $R$.
\end{proof}
\section{Finite-size criteria and the truncation property}\label{sec:bootstrap}
In this section, we iterate the bounds~\eqref{eq:void} and~\eqref{eq:gap}
derived from Lemma~\ref{lem:sprinkling} to obtain the key finite-size
criterion in Proposition~\ref{prop:start}, which enables us to deduce our main results. We continue to use the notations of the previous section. On a host of superlinear growth, the skeleton also has superlinear growth by \(d_G\le Ld_H\).
Theorem~1.12(ii) of Tessera and Tointon~\cite{tt}, with dimension
parameter one, gives an absolute \(\varepsilon_0>0\) such that if
\(|B_r|\le\varepsilon_0 r^2\) at any integer scale, then
\(|B_s|\le C(s/r)|B_r|\) for every \(s\ge r\). Consequently, the skeleton has at
least quadratic growth. Their Theorem~7.1 with dimension parameter two
gives an external vertex boundary of size at least \(c\sqrt{|W|}\) for
every finite \(W\). Each external boundary vertex supplies a distinct edge,
so with an absolute constant \(c>0\),
\begin{equation}\label{eq:iso-growth}
                         I(n)\ge c\sqrt n .
\end{equation}
Under the assumption~\eqref{eq:seed}, Lemma~\ref{lem:sprinkling}
now gives, at \(\beta=\beta_0+3u\),
\begin{align}
 \PP(S\cap L_m(\beta)=\varnothing)&\le A e^{-c\lambda\sqrt{|S|}},
                                                        \label{eq:void}\\
 \PP(m\le |C_x(\beta)|<m^{5/4})&\le
       2A\exp\{(\log 2)m^{1/4}-c\lambda\sqrt m\}.       \label{eq:gap}
\end{align}
Indeed, on the first event \(C_S(\beta)\) is a finite union of clusters, each
of size less than \(m\). It has at least \(|S|\) vertices and contains no
qualifying earlier component. On the second event at most
\(\lceil m^{1/4}\rceil\) disjoint earlier components of size \(m\) or
larger fit inside the root cluster at \(x\).

\subsection{Propagation from a finite ball}
Diskin et al.~\cite[§7]{derst} collect mass in successive neighbourhoods
at a fixed intensity. Here the target sizes increase at successive
intensities while the cutoff stays fixed. We state the dependence of the
finite-size criterion on the skeleton bounds so that we can apply it
uniformly to varying hosts. Choose a starting intensity \(\beta_*>0\),
a finite upper bound \(\bar\beta\) and \(u_0,\gamma\in(0,1]\) such that
\[
 \beta_2=\beta_*+3u_0,\qquad u_n=\gamma/n^2,\qquad
 \beta_{n+1}=\beta_n+3u_n\text{ for }n\ge2,\qquad \beta_\infty=\lim_n \beta_n<\bar\beta.
\]
We further take \(A,C\) from Lemma~\ref{lem:sprinkling} for \(\bar\beta,\Jlow,\Delta\), and put
\(\delta_*=\exp[-Cu_0^{-1}\log(2/u_0)]\).

\Needspace{14\baselineskip}
\begin{proposition}\label{prop:start}
Let \(H\) and \(J\) be as in Section~\ref{sec:model}. Assume the following.
\begin{enumerate}[label=\textup{(\roman*)},ref=(\roman*),nosep]
\item The skeleton \(G\) on \(V\) is connected and has degree at most
\(\Delta<\infty\). Its isoperimetric profile satisfies \(I(n)\ge c\sqrt n\)
for all integers \(n\ge1\), with \(c>0\) as in~\eqref{eq:iso-growth}.
Every edge \(\{x,y\}\) of \(G\) has rate \(J(x,y)\ge\Jlow>0\) and
host length \(d_H(x,y)\le R_G<\infty\).
\item A group acting transitively on \(V\) preserves \(H\), \(J\) and
\(G\). For the skeleton of Section~\ref{sec:contacts}, one can take \(\Gamma\).
\end{enumerate}

For every integer \(r_*\ge2\) there is a positive integer \(m_*\) depending
only on \(c,\Delta,\Jlow,\bar\beta,u_0,\gamma,r_*\), and
for each \(0<\xi<1\) there is a radius
\(s=s(c,\Delta,\Jlow,\bar\beta,u_0,\gamma,r_*,\xi)\) with the following
properties. For every starting intensity \(\beta_*>0\) with
\(\beta_\infty<\bar\beta\) and every finite cutoff \(R\ge R_G\), the bound
\begin{equation}\label{eq:start}
 \PP(B_{r_*-1}\cap L_{m_*,R}(\beta_*)=\varnothing)\le\delta_*
\end{equation}
implies
\[
 \PP\bigl(\exists x\in B_s: |C_{x,R}(\beta_\infty)|=\infty\bigr)\ge1-\xi,
 \qquad
 \theta_R(\beta_\infty)\ge\frac{1-\xi}{|B_s|}.
\]
\end{proposition}

\begin{proof}
The proof follows an idea originally developed by Sidoravicius and Sznitman~\cite[§2]{ss09} for the vacant set of random interlacements.
We first look in the search ball for a vertex whose cluster reaches an
earlier size threshold. By ruling out the intervening size intervals for
every vertex of the ball at successive sprinklings, we show that the
cluster of that same vertex reaches the target size.
As before, we suppress \(R\). For \(n\ge2\) let \(s(n)\) be the least radius with
\(|B_{s(n)}|\ge n^8\) and further define
\(m_n=\lceil e^{n^{12}}\rceil\) and \(\delta_n=e^{-n^3}\). Since
\(|B_{r+1}|\le(1+\Delta)|B_r|\), we have
\begin{equation}\label{eq:ball-volume}
 n^8\le |B_{s(n)}|\le(1+\Delta)n^8,\qquad |B_{s(n)+1}|\le(1+\Delta)^2 n^8.
\end{equation}
We write \hypertarget{stage-hypothesis}{\((\mathsf{H}_n)\)} for the induction hypothesis
\[
 \PP\big(B_{s(n)}\cap L_{m_n}(\beta_n)=\varnothing\big)\le\delta_n .
\]
Recall that the event inside the probability is that \(B_{s(n)}\) intersects no cluster
of size at least \(m_n\) at intensity \(\beta_n\).
For large \(n\), we have \[Cu_n^{-1}\log(2/u_n)=O(n^2\log n)\le n^3.\]
Consequently, \((\mathsf{H}_n)\) supplies the seed in \eqref{eq:void}--\eqref{eq:gap}
for the step from \(\beta_n\) to \(\beta_{n+1}\) with \(r=s(n)+1\), giving
\[-\log\lambda_n=C|B_{s(n)+1}|\log(2/u_n)=O(n^8\log n)=o(\log m_n).\]
Eventually we have \(m_{n+1}\le m_n^{5/4}\), since
\(\log m_{n+1}/\log m_n\to1\). Since also
\(c\lambda_n\sqrt{m_n}=m_n^{1/2-o(1)}\), we obtain from \eqref{eq:gap}, for
each fixed \(x\),
\begin{equation}\label{eq:loss}
 \PP(m_n\le |C_x(\beta_{n+1})|<m_{n+1})\le F_n\text{, where }F_n=e^{-m_n^{1/3}} .
\end{equation}

To prove \((\mathsf{H}_n)\) from earlier stages, start the search at
\(i=\lfloor(\log n)^{1/10}\rfloor\). Assume that \((\mathsf{H}_h)\) holds for every \(i\le h<n\),
with \(i\) large. By \eqref{eq:void} at stage \(i\),
\[
 \PP\bigl(B_{s(n)}\cap L_{m_i}(\beta_{i+1})=\varnothing\bigr)
 \le A e^{-c\lambda_i\sqrt{|B_{s(n)}|}}.
\]
On a hit, choose \(x\in B_{s(n)}\cap L_{m_i}(\beta_{i+1})\).
Exclude the event in \eqref{eq:loss} for every site of \(B_{s(n)}\) and
each \(i\le h<n\). The first exclusion gives size
at least \(m_{i+1}\) at that same intensity \(\beta_{i+1}\).
Monotonicity carries this bound to the next intensity, where the next
exclusion applies. The selected site then reaches \(m_n\) at \(\beta_n\).
A union bound gives, for all sufficiently large \(n\),
\begin{equation}\label{eq:transfer}
 \PP\bigl(B_{s(n)}\cap L_{m_n}(\beta_n)=\varnothing\bigr)
 \le A e^{-c\lambda_i\sqrt{|B_{s(n)}|}}+|B_{s(n)}|\sum_{h=i}^{n-1}F_h
 \le\delta_n .
\end{equation}
Indeed, \eqref{eq:ball-volume} and \(u_i=\gamma/i^2\) give
\[
 -\log\lambda_i\le C(1+\Delta)^2 i^8\log(2i^2/\gamma)
 =O((\log n)^{4/5}\log\log n)=o(\log n).
\]
Since \(|B_{s(n)}|\ge n^8\), we have \(c\lambda_i\sqrt{|B_{s(n)}|}\ge n^{4-o(1)}\). Also
\[\log m_i\sim(\log n)^{6/5}, \text{hence } m_i^{1/3}/n^3\to\infty.\]
Since eventually \(m_{h+1}^{1/3}\ge2m_h^{1/3}\), we further have
\(\sum_{h\ge i}F_h\le2F_i\). Using \(|B_{s(n)}|\le(1+\Delta)n^8\)
for the second term, we obtain \(o(e^{-n^3})\) for both terms in
\eqref{eq:transfer}. With \(c,\Delta,\Jlow,\bar\beta,\gamma\) fixed,
this convergence is uniform over all triples \((H,J,G)\) in the
proposition, all finite cutoffs \(R\ge R_G\), and all starting parameters
\(\beta_*,u_0\) satisfying \(\beta_\infty<\bar\beta\). Thus the same
threshold for \(n\) in \eqref{eq:transfer} works for all these choices.

For the first seed use the common lower coefficient
\(\lambda_*=\exp[-C(1+\Delta)^{r_*}\log(2/u_0)]\). Choose \(n_0\)
so the single-stage estimates hold and \(Ae^{-c\lambda_* n^4}\le\delta_n\)
for all \(n\ge n_0\). Choose \(N\ge n_0\) so that for every \(n>N\),
\(n_0\le i(n)<n\) and \eqref{eq:transfer} holds. By \eqref{eq:ball-volume}
and the formula for \(\lambda_*\), these choices use only
\(A,C,c,\Delta,u_0,\gamma,r_*\). Set \(m_*=m_N\).
The ball test \eqref{eq:start} supplies \eqref{eq:void} at
\(\beta_2\) with target \(m_N\). Applied to \(B_{s(n)}\) it proves \((\mathsf{H}_n)\) for
\(n_0\le n\le N\), since \(\beta_n\ge \beta_2\) and \(m_n\le m_N\).
Induction via \eqref{eq:transfer} now proves \((\mathsf{H}_n)\) for every \(n>N\).

Finally choose \(k\ge N\) with
\(\delta_k+(1+\Delta)k^8\sum_{h\ge k}F_h<\xi\).
By \((\mathsf{H}_k)\), with probability at least \(1-\delta_k\) the ball
\(B_{s(k)}\) contains a site \(x\) with \(|C_x(\beta_k)|\ge m_k\).
We exclude every subsequent size interval at every site of this ball.
With probability at least \(1-\xi\), some vertex of \(B_{s(k)}\)
therefore belongs to an infinite cluster at \(\beta_\infty\).
Every infinite connected locally finite graph has a
geodesic ray from its root, so \(s(k)\le k^8\). We may therefore take
\(s=k^8\), with \(k\) chosen using only \(N,\Delta,\xi\).
By transitivity each vertex of \(B_{k^8}\) has percolation probability
\(\theta_R(\beta_\infty)\). A union bound finally gives
\[
 1-\xi\le\PP\bigl(\exists x\in B_{k^8}: |C_{x,R}(\beta_\infty)|=\infty\bigr)
 \le |B_{k^8}| \theta_R(\beta_\infty).
\]
\end{proof}

The truncation propertyis now a simple consequence of the finite-size criterion.

\begin{proof}[Proof of Theorem~\ref{thm:truncation}]
Connected support forces \(M>0\), and \(1/M\le\beta_{\mathsf{c}}<\infty\).
Indeed, for \(\beta M<1\)
the expected number of open self-avoiding paths of length \(k\) from
\(o\) is at most \((\beta M)^k\), by independence along each path and
summation over its successive vertices. Thus \[\EE|C_o(\beta)|\le
\sum_{k\ge0}(\beta M)^k<\infty.\] Conversely, the superlinear skeleton
satisfies \(p_{\mathsf{c}}(G)<1\) by~\cite[Theorem~1.3]{dgrsy}. At any \(\beta\) with
\(1-e^{-\beta \Jlow}>p_{\mathsf{c}}(G)\), the open skeleton dominates supercritical
homogeneous percolation on \(G\).

We fix \(\beta_{\mathsf{c}}<\beta_*<\beta\) and choose the increments with
\(\beta_\infty<\bar\beta=\beta\). At \(\beta_*\) the full graph has an infinite
component almost surely. Its existence has positive probability and is
unchanged by finite modifications of bonds, so the zero-one law applies.
Now, choose \(r_*\ge2\) so \(B_{r_*-1}\) misses every such component with
probability less than \(\delta_*/2\), and take \(m_*\) from
Proposition~\ref{prop:start}. A hit on a cluster of at least \(m_*\)
vertices has a finite tree witness. As \(R\to\infty\) the ball-hit
probability increases to its full-model value, at least \(1-\delta_*/2\).
Some finite \(R\ge R_G\) therefore satisfies \eqref{eq:start}. Taking
\(\xi=1/2\) gives \(\theta_R(\beta)\ge\theta_R(\beta_\infty)>0\).
By monotonicity the decreasing limit of \(\beta_{\mathsf{c}}(R)\)
is at least \(\beta_{\mathsf{c}}\) and at most each finite \(\beta>\beta_{\mathsf{c}}\).
\end{proof}

\subsection{The subcritical finite-set criterion}
We now recall the lower semicontinuity of the critical
intensity needed for Corollary~\ref{cor:kernel} and
Theorem~\ref{thm:locality}\textup{\ref{it:locality-tight}} by showing that,
under local convergence and the tail condition~\eqref{eq:tight}, each
\(\beta<\beta_{\mathsf{c}}\) remains subcritical for all sufficiently large \(i\).

For a finite set \(S\ni o\) define
\[
 \varphi_{\beta,J}(S)=\sum_{x\in S}\PP_{\beta,J}(o\leftrightarrow x
              \text{ inside }S)\sum_{y\notin S}\bigl(1-e^{-\beta J(x,y)}\bigr).
\]
Duminil-Copin and Tassion~\cite[§1.1, (1.1)--(1.2)]{dct} prove that
\[
 \beta_{\mathsf{c}}
 =\sup\bigl\{\beta\ge0: \varphi_{\beta,J}(S)<1
            \text{ for some finite }S\ni o\bigr\}.
\]
Their model allows infinite range and the
transitive symmetry in \eqref{eq:assumptions}.

\begin{lemma}\label{lem:subcritical}
For locally converging pairs satisfying \eqref{eq:assumptions}
and \eqref{eq:tight}, \(\liminf_i\beta_{\mathsf{c},i}\ge\beta_{\mathsf{c}}\), at arbitrary
host growth and for arbitrary positive supports.
\end{lemma}
\begin{proof}
Fix \(0<\beta<\beta_{\mathsf{c}}\). Monotonicity gives a finite \(S\ni o\) with a
strict test margin. For each fixed \(D\), transfer \(S\) and its
\(D\)-neighbourhood in a sufficiently large matched host ball.
The internal connection probabilities converge as polynomials in finitely
many bond probabilities, and so do the exit sums restricted to host
length at most \(D\). The omitted terms in the two tests are bounded by
\(\beta|S|\tail_i(D)\) and \(\beta|S|\tail(D)\), using transitivity and
\(1-e^{-\beta w}\le \beta w\). Choose \(D\) large for the margin, then \(i\) large.
The transported test is less than one, hence \(\beta_{\mathsf{c},i}\ge \beta\).
Taking all such \(\beta\) proves the bound, including when \(\beta_{\mathsf{c}}=\infty\).
\end{proof}
\begin{proof}[Proof of Corollary~\ref{cor:kernel}]
Suppose \(J_i\to J\) in \(\ell^1(\Z^d)\). The rates converge pointwise,
and \(\tail_i(D)\le\tail(D)+\|J_i-J\|_1\). Since \(J\) is summable,
Lemma~\ref{lem:subcritical} gives \(\liminf_i\beta_{\mathsf{c}}(J_i)\ge\beta_{\mathsf{c}}(J)\).
Fix \(\beta_{\mathsf{c}}(J)<\beta_0<\beta<\infty\). The support of \(J\) generates
\(\Z^d\), so the positive-rate bonds form a connected graph.
Theorem~\ref{thm:truncation} gives a finite cutoff that percolates at \(\beta_0\).
It retains only finitely many displacements \(z\) with \(J(z)>0\).
For all sufficiently large \(i\), we have \(\beta J_i(z)\ge \beta_0 J(z)\) for every
such \(z\). Thus the model with kernel \(J_i\) at intensity \(\beta\) dominates
the percolating cutoff, so \(\limsup_i\beta_{\mathsf{c}}(J_i)\le \beta\).
Letting \(\beta\downarrow\beta_{\mathsf{c}}(J)\) proves continuity.
\end{proof}
\section{Finite supercritical clusters}\label{sec:convergence}
In this section we discuss supercritical sharpness.The two metrics in Section~\ref{sec:contacts} give comparable edge
boundaries. Each host edge crossing \(W\) has an inner endpoint within
\(G\)-distance \(L\) of an inner \(G\)-boundary vertex, by its replacement
path. Because degrees are bounded, we have \(|\partial_H W|\le C|\partial_G W|\).
The reverse bound follows by replacing each \(G\)-edge with a host path
of length at most \(R_G\). Taking minima gives \(I_H(n)\asymp I_G(n)\).

\subsection{Infinite exterior targets}
\begin{lemma}\label{lem:finite-tail}
Under the assumptions and with the constants of Lemma~\ref{lem:sprinkling},
suppose \(B_{r-1}\) misses all infinite cutoff clusters at \(\beta_0\)
with probability at most \(\exp[-Cu^{-1}\log(2/u)]\).
Then at \(\beta=\beta_0+3u\),
\begin{equation}\label{eq:finite-tail}
 \PP(n\le |C_{o,R}(\beta)|<\infty)\le A e^{-\lambda I_G(n)},\qquad
 \lambda=\exp[-C|B_r|\log(2/u)] .
\end{equation}
\end{lemma}
\begin{proof}
The ball supplies \eqref{eq:seed} for every \(m\). We may use
\eqref{eq:comparison} with \(S=\{o\}\) and \(k=0\). On the event
\(n\le |C_{o,R}(\beta)|<\infty\), all the earlier components inside this
cluster have size less than \(m\) as soon as \(m>|C_{o,R}(\beta)|\).
The events on the left of \eqref{eq:comparison} therefore increase
to the event in \eqref{eq:finite-tail} as \(m\to\infty\).
\end{proof}

\begin{proof}[Proof of the upper bound in Theorem~\ref{thm:volume}]
Fix a finite \(\beta>\beta_{\mathsf{c}}\). We seek constants \(A,c>0\) and a finite
\(R_0\) such that, for every integer \(n\ge1\),
\[
 \PP\bigl(n\le |C_{o,R}(\beta)|<\infty\bigr)\le A e^{-cI_{J_R}(n)}
 \qquad(R_0\le R\le\infty).
\]
We first make the skeleton bound~\eqref{eq:finite-tail} uniform over these
cutoffs and deduce uniform integrability of the finite root-cluster sizes.
We then adapt the exterior exploration to obtain the weighted profile \(I_{J_R}\).

Choose \(\beta_0>\beta_{\mathsf{c}}\) and \(0<u\le1\) with \(\beta=\beta_0+3u\).
By Theorem~\ref{thm:truncation}, some cutoff \(R_0\ge R_G\) percolates at
\(\beta_0\), so an infinite cluster exists almost surely. Since the skeleton
balls exhaust \(V\), we can choose \(r\ge2\) so that
\[
 \PP\bigl(\exists x\in B_{r-1}: |C_{x,R_0}(\beta_0)|=\infty\bigr)
 \ge 1-\delta,\qquad \delta=\exp[-Cu^{-1}\log(2/u)].
\]
Under the common coupling, each infinite cluster at \(R_0\) lies in an infinite
cluster at every larger cutoff. Thus the same ball satisfies~\eqref{eq:seed}
at \(\beta_0\) for every \(m\ge1\) and \(R_0\le R\le\infty\).
Lemma~\ref{lem:finite-tail} gives~\eqref{eq:finite-tail} with the same
\(A,\lambda\) for all finite \(R\ge R_0\).

We write \(X_R\) for the size of \(C_{o,R}(\beta)\) when this cluster is
finite, and set \(X_R=0\) when it is infinite. On \(\{X_\infty\ge n\}\),
with \(n\ge1\), the full root cluster has a finite open spanning tree.
Every sufficiently large cutoff retains all edges of this tree. Since
\(C_{o,R}(\beta)\subseteq C_o(\beta)\), the two clusters then coincide.
Thus \(X_R\ge n\) for all sufficiently large \(R\) on this event.
Fatou's lemma applied to the indicators gives
\[
 \PP(X_\infty\ge n)
 \le \liminf_{R\to\infty}\PP(X_R\ge n)
 \le A e^{-\lambda I_G(n)} .
\]
The boundary comparison at the start of this section gives
\(I_G(n)\ge b I_H(n)\) for some \(b>0\). Hence
\(\PP(X_R\ge n)\le A e^{-b\lambda I_H(n)}\) for every \(R_0\le R\le\infty\).
Also, \(I_G(n)\ge c\sqrt n\) by \eqref{eq:iso-growth}. For every integer
\(k\ge1\), summing the tail probabilities gives
\[
 \begin{aligned}
 \EE[X_R\ind_{\{X_R\ge k\}}]
 &= k\PP(X_R\ge k)+\sum_{n>k}\PP(X_R\ge n)\\
 &\le A\left(k e^{-c\lambda\sqrt k}+\sum_{n>k}e^{-c\lambda\sqrt n}\right).
 \end{aligned}
\]
At \(k=1\) this gives the bound \(\sup_{R_0\le R\le\infty}\EE[X_R]<\infty\)
used in the proof of Corollary~\ref{cor:density}.
As \(k\to\infty\) the right-hand side tends to zero, so the \(X_R\)
are uniformly integrable over the same cutoffs.

For the bound with \(I_{J_R}\), give each unordered pair \(\{x,y\}\) weight
\(w(x,y)=J_R(x,y)/(1\vee M)\). We sum these weights once per pair,
whether open or closed.

For disjoint sets \(A,B\), write
\(w(A,B)=\sum_{x\in A, y\in B}w(x,y)\). When \(A\) is finite, this is
the normalised retained interaction \(\mathcal{I}_R(A,B)/(1\vee M)\).
For a prescribed finite nonempty \(S\), put
\(P=\inf_{S\subseteq W, |W|<\infty}w(W,W^c)\).

\smallskip\noindent\emph{Claim.}
Fix \(\beta_1=\beta_0+2u\), \(1-\eps=e^{-u\Jlow/4}\) and the ball
\(B_{r-1}\) chosen at cutoff \(R_0\). There are constants \(s,\rho>0\)
for which the following weighted version of~\eqref{eq:contact} holds.
\[
 \PP\bigl(\mathcal I_R(S,L_m^S(\beta_1))\ge\Jlow h\bigr)
 \ge \tfrac{s}{4}(1-\eps)^h,\qquad
 -\log\rho\le C_1|B_r|\log(2/u).
\]
The probability bound holds for every integer \(m\ge1\), every
\(R_0\le R\le\infty\), every finite nonempty \(S\), and every integer
\(1\le h\le\rho P\).

To finish the upper bound in Theorem~\ref{thm:volume}, given the claim, take \(S\) to be a
possible value of the finite final root cluster with \(|S|\ge n\). Then
\(P\ge I_w(n)\), so the colouring argument for~\eqref{eq:comparison} can use
the claim with \(h=\lfloor\rho I_w(n)\rfloor\). If \(h=0\), the contact event is certain.
Taking \(k=0\) and letting \(m\to\infty\) gives the result since
\(I_w(n)=I_{J_R}(n)/(1\vee M)\).

The remainder of the proof is devoted to proving the claim. Fix a finite window
\(\Lambda\supseteq S\) as in Lemma~\ref{lem:sprinkling}. We explore \(S\setcomp\)
in rounds, starting with the certified set \(K=\Lambda\setcomp\) and the
unexplored set \(U=\Lambda\setminus S\). Split the tree field into independent
tree and bridge fields of duration \(u/2\) each. For each \(x\in S\setcomp\),
fix a spanning tree \(T_x\) of the ball of radius \(r-1\) about \(x\) in
\(G[S\setcomp]\). If its edges are still unexamined in the tree field,
they are all open there with probability at least \(s=(1-e^{-u\Jlow/2})^{|B_r|}\).

We begin each round by checking whether \(\mathcal{I}_R(S,K)\ge \Jlow h\).
If so, we stop with the required contact. Otherwise let \(U_+\) consist of
the centres in \(U\) whose radius-\((r-1)\) ball
passes the outwards check with probability at least \(1-\sqrt\delta\).
At the remaining centres \(U_-=U\setminus U_+\), the inwards check
succeeds with at least the same probability. The estimates in Lemma~\ref{lem:sprinkling}
for interaction with \(S\) and attachment to \(K\) have combined error at most \(\eps/2\).
An open \(T_x\) connects all the base components meeting its ball. Thus a centre
\(x\in U_+\) whose tree edges are still unexamined qualifies for \(K\) with
probability at least \(s/2\).

A centre is \emph{available} if its distance in \(G\)
from each endpoint of every previously selected open
bridge exceeds \(2r\). Its tree then shares no edge with any tree inspected
in an earlier trial.
The cut has weight \(w(S\cup U_-,K\cup U_+)\ge P\), since \(S\cup U_-\)
is a finite superset of \(S\). If enough of this weight runs directly
from \(S\) to available centres in \(U_+\), one round can supply all the
required contact. Otherwise we use the remaining weight to look for
bridges from \(U_-\) to \(U_+\cup K\).

We write
\(D_+=w\bigl(S,\{y\in U_+:y\text{ is available}\}\bigr)\).
Let \(\mathcal F\) be the history at the start of this round. If
\(D_+\ge P/4\), this is the last round. Let \(Y\) be the contribution to
\(D_+\) from available centres that qualify for \(K\). Summing their
individual qualification probabilities with weights \(w(S,\{y\})\) gives
\[
 0\le Y\le D_+,\qquad \EE[Y\mid\mathcal F]\ge sD_+/2.
\]
Splitting the expectation at \(sD_+/4\) therefore gives
\[
 \PP(Y\ge sD_+/4\mid\mathcal F)\ge s/4.
\]
On this event the retained interaction gained is at least
\(Y\ge sD_+/4\ge sP/16\ge\Jlow h\), provided \(\Jlow\rho\le s/16\).

If \(D_+<P/4\), we use unread bridge pairs from \(U_-\) to \(U_+\cup K\) with
both endpoints available and test a finite batch with total \(w\)-weight
in \([1,2]\). Since \(J_R\ge w\), it contains an open bridge with
probability at least \(1-e^{-u/2}\).
If so, take the first open bridge. At each endpoint \(x\notin K\), inspect
the edges of \(T_x\) in the tree field. The bridge is usable if all these
edges are open. Reserve both endpoints regardless of the outcome. The required
trees open together with probability at least \(s^2\), even when they overlap.
Write \(\mathcal F_j\) for the history just before trial \(j\) on reaching
that trial. The batch estimate and the tree test give
\[
 \PP\bigl(\text{trial }j\text{ finds a usable bridge}\mid\mathcal F_j\bigr)
 \ge p,\qquad p=(1-e^{-u/2})s^2.
\]
Choose \(\ell\) with \((1-p)^\ell\le\eps/2\). Iterating the conditional
bound until the first usable bridge gives
\[
 \PP\bigl(\text{no usable bridge in the first }\ell\text{ trials}
           \mid\mathcal F\bigr)\le(1-p)^\ell\le\eps/2.
\]
At most \(2+2|B_{2r}|\) weight per trial is lost to
tested pairs and forbidden centres, since \(\sum_y w(x,y)\le M/(1\vee M)\le1\)
for every \(x\). Choose \(\rho\le1/8\) so small that throughout \(h\ell\) trials
this loss is at most \(P/8\) and \(\Jlow\rho\le s/16\). Removing also the
weight to \(K\) directly from \(S\) and the weight \(D_+\) leaves more
than \(P/2>1\) available. Each pair weighs at most one, so the required
batch exists.

For the first usable bridge, we explore the base components in \(U\) meeting
the selected balls. Their union has interaction at least \(\Jlow\) with \(S\)
by the inwards check and qualifies
by the outwards check or the bridge to \(K\), except with probability
\(\eps/2\). The open bridge and trees connect this union. On success, move it
from \(U\) to \(K\) and begin the next round.
The base and joining queries are absorbed in \(K\) as in
Lemma~\ref{lem:sprinkling}. Bridge queries use a separate field and
tested trees are reserved, so the next round retains the stated
conditional laws. At full range a joining query from the finite union to
\(K\) tests a set of pairs of finite total rate. At most \(h\) successful
rounds suffice, and the terminal factor \(s/4\) is paid once. Since the total
rate out of \(S\) is finite, exhausting the window gives the interaction
estimate for \(L_m^S(\beta_1)\). This proves the claim and completes the proof.\end{proof}

\begin{proof}[Proof of Corollary~\ref{cor:density}]
The difference $\theta(\beta)-\theta_R(\beta)$ is the probability that
the full cluster of $o$ is infinite and $D=C_{o,R}(\beta)$ is finite. An omitted open bond
must then leave $D$. Given the $\sigma$-field $\mathcal F_R$ of the
retained graph at $\beta$, the omitted bonds have their original laws.
On $\{|D|<\infty\}$, a union bound and transitivity give
\[
 \begin{aligned}
 \PP\bigl(\text{an omitted open bond leaves }D\mid\mathcal F_R\bigr)
 &\le \sum_{\substack{x\in D, y\notin D\\d_H(x,y)>R}}
           (1-e^{-\beta J(x,y)})\\
 &\le \beta|D|\tail(R).
 \end{aligned}
\]
Hence for $R\ge R_0$,
\[
 \theta(\beta)-\theta_R(\beta)
 \le \beta \tail(R)\sum_{n\ge1}\PP(n\le |D|<\infty)
 \le \beta \tail(R)\sum_{n\ge1} A e^{-\lambda I(n)} .
\]
The series converges by~\eqref{eq:iso-growth}.

For the converse, require exactly one arrival at \(o\) by time \(\beta\),
along a bond whose far endpoint percolates with all bonds at \(o\) removed.
Let $\mathcal I$ and
$\mathcal I^\circ$ be the sets of vertices in infinite components of the
full graph at $\beta$ before and after the removal. The number of incident
arrivals is Poisson with mean \(\beta M\), so \(o\) has finitely many open
neighbours almost surely. Each piece
of its former cluster off $o$ contains a former neighbour, so there are
only finitely many pieces. Only the finite pieces and possibly $o$ can
lose infinite membership. Thus $\mathcal I\setminus\mathcal I^\circ$
is almost surely finite. For every $y$ with $d_H(o,y)>R$,
\[
 \PP(y\in\mathcal I^\circ)\ge\theta(\beta)-
 \PP\big(\mathcal I\setminus\mathcal I^\circ\not\subseteq B^H_R(o)\big)
 \ge \tfrac12\theta(\beta)
\]
once $R$ is large, uniformly in $y$. Here $\PP(y\in\mathcal I)=\theta(\beta)$
by transitivity, and the error tends to zero by exhaustion.

The event that the sole incident arrival is on \(\{o,y\}\) has probability
\(\beta J(o,y)e^{-\beta M}\) and is independent of \(\{y\in\mathcal I^\circ\}\).
If both events occur and \(d_H(o,y)>R\), then \(o\) belongs to an infinite
cluster at full range and is isolated at cutoff \(R\). The events for distinct
\(y\) are disjoint. Thus, for all sufficiently large \(R\),
\[
 \theta(\beta)-\theta_R(\beta)
 \ge \beta e^{-\beta M}\sum_{d_H(o,y)>R}J(o,y) \PP(y\in\mathcal I^\circ)
 \ge c_\beta\tail(R),
\]
where \(c_\beta=\tfrac12\beta e^{-\beta M}\theta(\beta)\).
\end{proof}

\subsection{The cost of closing a finite set}
We now prepare the proof of the lower bound in Theorem~\ref{thm:volume}.
Let \(F\) have every positive-rate pair of host length at most \(R_0\)
as an edge, so it contains \(G\). Inside a finite set \(W\ni o\), we
connect the root to every vertex of the inner \(F\)-boundary. The root
cluster then contains every vertex that reaches this boundary in \(F[W]\).
Independently closing all bonds leaving \(W\) keeps the cluster finite.

Transitivity and local finiteness give a
positive minimum edge rate \(\Jlow_F\). We write
\(\theta_0=\theta_{R_0}(\beta)>0\) and
\(Q_J(W)=\sum_{x\in W, y\notin W}J(x,y)\).
For every finite \(F\)-connected \(W\ni o\) of size at least \(2n/\theta_0\),
\begin{equation}\label{eq:closing}
 \PP\bigl(n\le |C_{o,R}(\beta)|<\infty\bigr)\ge(\theta_0/2)\exp[-C Q_J(W)]
                       \qquad(R_0\le R\le\infty).
\end{equation}
Indeed the inner \(F\)-boundary \(B\) of \(W\) has
\(|B|\le Q_J(W)/\Jlow_F\). Every \(v\in W\) reaches \(B\) inside \(F[W]\)
with probability at least \(\theta_0\), by following an infinite open
path to its first exit. The internal product law is positively
associated and every edge marginal is at least \(p_0=1-e^{-\beta \Jlow_F}\).
Let \(Z\) count the vertices of \(W\) connected to \(B\) in \(F[W]\) and
put \(b_0=(p_0\theta_0/2)^{3/\theta_0}\). The finite-graph gluing lemma
of Easo, Severo and Tassion~\cite[Proposition~3]{est}, applied to \(F[W]\),
gives the first bound below. Summing the vertex estimates gives the second,
and the third follows from \(Z\le |W|\).
\[
 \begin{aligned}
 \PP\left(\bigcap_{v\in B}\{o\leftrightarrow v\text{ in }F[W]\}\right)
     &\ge b_0^{|B|},\\
 \EE Z=\sum_{v\in W}\PP(v\leftrightarrow B\text{ in }F[W])
     &\ge \theta_0|W|,\\
 \PP\bigl(Z\ge\theta_0|W|/2\bigr)&\ge\theta_0/2.
 \end{aligned}
\]
Both events are increasing, so Harris's inequality gives
\[
 \PP\left(
   \bigcap_{v\in B}\{o\leftrightarrow v \text{ in } F[W]\}
   \cap \left\{Z\ge \frac{\theta_0|W|}{2}\right\}
 \right)
 \ge \frac{\theta_0}{2} b_0^{|B|}.
\]
Together they connect at least \(n\) vertices to \(o\). The crossing bonds
are independent of the internal bonds in \(F[W]\), and in the full model
\[
 \PP\bigl(\text{all bonds between }W\text{ and }W\setcomp
          \text{ are closed at }\beta\bigr)=e^{-\beta Q_J(W)}.
\]
This proves \eqref{eq:closing} simultaneously at the indicated cutoffs.

To use \eqref{eq:closing} at the isoperimetric scale we need a connected
set of sufficient volume. If every component of an isoperimetric minimiser
is too small, we choose one with small boundary relative to its volume
and join disjoint translates of it along a geodesic. A bound on the
component's diameter controls the length needed to join successive copies.
For every \(K\ge1\) and \(n\ge1\) there is a
finite \(G\)-connected \(W\ni o\) with
\[
                |W|\ge Kn,\qquad |\partial_G W|\le C_K I_G(n).
\]
Now, choose \(U\) attaining the integer minimum \(I_G(n)\). If one
\(G\)-component of \(U\) has size at least \(Kn\), we translate it through
\(o\). Otherwise some component \(A\) has
\(|\partial_G A|/|A|\le I_G(n)/n\), by summing component boundaries.
By \eqref{eq:iso-growth} and Diskin et al.~\cite[Proposition~6.1]{derst},
its ambient diameter \(D\) is at most \(C|\partial_G A|\).
We place \(m=\lceil Kn/|A|\rceil\) translates of \(A\) along an infinite
\(G\)-geodesic from \(o\), with a marked vertex at positions
\(0,2D+1,\ldots,(m-1)(2D+1)\), so the vertices' radius-\(D\) balls are disjoint.
Adjoining the intervening geodesic segment and calling the resulting set \(W\), we obtain
\[
 |\partial_G W|\le m|\partial_G A|+\Delta[1+(m-1)(2D+1)]
       \le C m|\partial_G A|\le 2CK I_G(n).
\]

\begin{proof}[Lower bound in Theorem~\ref{thm:volume}]
By the preceding construction with \(K=2/\theta_0\), it suffices to
bound \(Q_J(W)\le C|\partial_G W|\). If \(H\) is nonamenable, boundary
comparability gives \(|\partial_G W|\ge c|W|\), and
\(Q_J(W)\le M|W|\).

On an amenable host we distribute the bond rates over shortest skeleton
paths. For each path from \(W\) to its complement, we assign its share
of the rate to its first exit edge. The mass-transport identity bounds
the total assigned to each such edge by the first length moment in the
skeleton.

We first verify \eqref{eq:mtp} for the common transitive action.
Take a nonnegative diagonally
\(\Gamma\)-invariant \(f\), bound its values, and restrict to pairs at
host distance at most \(k\). By transitivity, every vertex sends a total
mass \(s\) and receives a total mass \(t\). For any finite \(A\),
\(s|A|\le t|N_k(A)|\) and \(t|A|\le s|N_k(A)|\), where \(N_k\) is the
host \(k\)-neighbourhood. Along a Følner sequence the neighbourhood
ratio tends to one by bounded degree, giving \(s=t\). Monotone
convergence now allows to remove the finitisation restrictions.

Now distribute each ordered rate \(J(x,y)\) equally over the finitely
many shortest \(G\)-paths from \(x\) to \(y\). Let \(f(x,z)\) be the total
weight of departures from \(z\) along routes starting at \(x\).
The total mass sent from \(o\) is \(\mu_G=\sum_y d_G(o,y)J(o,y)\le
L\sum_y d_H(o,y)J(o,y)\). By \eqref{eq:mtp}, the total weight of
departures from any vertex \(z\) is \(\sum_x f(x,z)=\mu_G\).
For \(x\in W\) and \(y\notin W\), assign each path's share of \(J(x,y)\)
to the first edge on which it leaves \(W\). Write \(a(e)\) for the total
weight assigned to \(e\in\partial_G W\). These first exits are among the
departures from the endpoint of \(e\) in \(W\), so \(a(e)\le\mu_G\).
Each path contributes its share exactly once, giving
\[
 Q_J(W)=\sum_{e\in\partial_G W}a(e)\le\mu_G|\partial_G W|.
\]
The finite first moment and~\eqref{eq:closing} now give the asserted lower bound.
\end{proof}

\subsection{Polynomial growth and radius}
\begin{proof}[Volume bound in Corollary~\ref{cor:profiles}]
Suppose that \(|B^H_r|\asymp r^d\), \(d\ge2\), then the same holds for the skeleton \(G\).
Theorem~7.1 of Tessera and Tointon~\cite{tt} gives
\(I_G(n)\ge c n^{(d-1)/d}\). For the reverse inequality choose
\(\ell\asymp n^{1/d}\) with \(|B^G_\ell|\ge n\). Summing the boundaries
of concentric \(G\)-balls of radii \(\ell,\ldots,2\ell\) counts each
edge at most once, so some radius has boundary of order at most
\(|B^G_{2\ell+1}|/\ell\), which implies the upper probability bound.

For the lower bound use \(W_r=B^F_r(o)\), which also has volume of
order \(r^d\), since \(d_F\le d_G\le Ld_H\) and \(d_H\le R_0d_F\).
When \(Q_J(W_r)\) is summed over \(\ell\le r\le2\ell\), an ordered pair
from \(x\) to \(y\) occurs for at most
\(\min(\ell+1,d_F(x,y))\le C\min(\ell,d_H(x,y))\) radii, and only
if \(x\in W_{2\ell}\). Summing over the pairs and then averaging over the
\(\ell+1\) integer radii gives
\[
 \begin{aligned}
 \sum_{r=\ell}^{2\ell}Q_J(W_r)&\le C|W_{2\ell}|U(\ell),\\
 \min_{\ell\le r\le2\ell}Q_J(W_r)
 &\le \frac{1}{\ell+1}\sum_{r=\ell}^{2\ell}Q_J(W_r)
 \le C\ell^{d-1}U(\ell).
 \end{aligned}
\]
Now we may choose \(\ell\asymp n^{1/d}\) so that \(|W_\ell|\ge 2n/\theta_0\),
apply \eqref{eq:closing}, and use that \(U(cs)\le\max(1,c)U(s)\).

For the power laws discussed after Corollary~\ref{cor:profiles}, dyadic annuli give
\(\tail(r)\le C r^{-d(\alpha-1)}\). Conversely, a fixed \(K>1\) large
enough gives \(|B^H_{Kr}\setminus B^H_r|\ge c r^d\) at large \(r\),
and the minimum rate on this annulus gives the reverse inequality.
Finally, integrating \(\tail\) from \(0\) to \(r\) gives \(U(r)\), including the
logarithm when \(d(\alpha-1)=1\).

At the marginal exponent take any finite nonempty \(W\subset V\).
We mark a shortest path at regular intervals and move each mark
independently at random within a ball about its position. Averaging the
triangle inequality along this perturbed path compares the variation of
\(\ind_W\) at long and short distances. Summing the resulting lower
bound over dyadic scales gives the logarithmic factor.

We set \(f=\ind_W\), \(N=|W|\) and \(V(r)=|B^H_r(o)|\), and choose an integer
\(L\asymp N^{1/d}\) with \(V(L)\ge2N\).
Set further \(E_r=\sum_x\sum_{y\in B^H_r(x)}|f(x)-f(y)|\), then it follows that \(E_L/V(L)\ge N\).
For integers \(1\le r\le L\), choose \(y\) uniformly in \(B^H_L(x)\) and take a uniformly
chosen shortest path from \(x\) to \(y\). For \(i=0,\ldots,\lceil L/r\rceil\),
place mark \(i\) at distance \(\min\{ir,d_H(x,y)\}\) from \(x\) along the
path. Thus every index with \(ir\ge d_H(x,y)\) places a mark at \(y\).
Given the path, move each mark independently to a uniformly chosen vertex
of the radius-\(r\) ball about its initial position, even when several
marks start at \(y\). The chain from \(x\) through the moved marks to \(y\)
has \(\lceil L/r\rceil+2\) steps, each of length at most \(3r\).

Under counting measure on \(x\), every moved mark has counting marginal.
Its invariant transition kernel has row sum one, constant column sum
\(b_0\) and displacement at most \(D=L+r\). Counting over balls bounds
both \(b_0\) and \(1/b_0\) by \(V(t+D)/V(t)\), whose liminf is one by
polynomial growth. Conditional independence of the moves therefore bounds
the mass on each ordered pair at each interior step by \(1/V(r)\).
The first step is uniform about \(x\). The last mark is uniform about
\(y\), which also has counting marginal. The triangle inequality gives
\[
 N\le\frac{E_L}{V(L)}\le(\lceil L/r\rceil+2)\frac{E_{3r}}{V(r)}.
\]
Thus \(r^{-d-1}E_{3r}\ge cN/L\) at each dyadic \(r\le L\).
In their sum a pair at large distance \(s\) receives weight at most
\(Cs^{-d-1}\le C'J(x,y)\). The bounded-distance crossing pairs number
at most \(C|\partial_G W|\le C Q_J(W)/\Jlow\) by the metric comparison.
Hence \(Q_J(W)\ge c(N/L)\log(2+L)\), as required.
\end{proof}

\begin{proof}[Radius bound in Corollary~\ref{cor:profiles}]
Set \(C=C_o(\beta)\) and \(\operatorname{rad}_H C=\sup_{x\in C}d_H(o,x)\).
For distinct \(y\ne o\) the events \(C=\{o,y\}\) are disjoint. Writing
\(w=J(o,y)\), we have
\[
 \PP(C=\{o,y\})=(1-e^{-\beta w})e^{-\beta(2M-2w)}
 \ge\beta w e^{-2\beta M}.
\]
Summing over \(d_H(o,y)>r\) gives, on every host,
\[
 \PP\bigl(\operatorname{rad}_H C>r, |C|<\infty\bigr)
 \ge\sum_{d_H(o,y)>r}\PP(C=\{o,y\})
 \ge\beta e^{-2\beta M}\tail(r).
\]

For the upper bound fix \(m\ge1\). If \(m\le |C|<2m\) and the radius
exceeds \(r\), a simple open path from the root to distance greater than
\(r\) uses fewer than \(2m\) edges, so at least one has host length greater than
\(r/(2m)\). We count such edges at endpoints whose component retains at
least half the cluster after one copy of the edge is removed.

For \(s\ge0\), let \(E_{m,s}\) mean that \(m\le |C|<\infty\)
and \(C\) contains an open edge of host length greater than \(s\). Define
\(f_m(k)=k\ind_{\{m/2\le k<\infty\}}\) for finite \(k\) and set
\(f_m(\infty)=0\). We claim
\begin{equation}\label{eq:long-edge}
 \PP(E_{m,s})\le 2\beta\tail(s) \EE f_m(|C|).
\end{equation}
For this transport keep every arrival as an edge. In each finite cluster
\(D\) with \(|D|\ge m\), consider each edge copy of length greater than \(s\).
Every vertex of \(D\) sends one unit to each endpoint whose component
after deleting that copy contains at least \(|D|/2\) vertices. At least one
endpoint qualifies, since deleting the copy either leaves \(D\) connected or splits it in two.
Thus \(\PP(E_{m,s})\) is at most the expected mass sent by \(o\), which
equals the expected mass received by \(o\) by~\eqref{eq:mtp}.

Write \(N=(N_e)_e\) for the arrival counts, \(C_o(N)\) for the root
cluster, and \(\delta_e\) for one copy on the pair \(e\). If \(o\) qualifies
for a copy on \(e\), it receives \(|D|\le 2f_m(|C_o(N-\delta_e)|)\) units
for that copy. For any nonnegative measurable function \(F\) of the counts,
\[
 \EE[N_e F(N-\delta_e)]=\beta J_e \EE F(N),
\]
with zero contribution when \(N_e=0\). Indeed, condition on the other
counts and use \(k\PP(N_e=k)=\beta J_e\PP(N_e=k-1)\) for \(k\ge1\),
where \(J_e=J(x,y)\) for \(e=\{x,y\}\).
Taking \(F(N)=f_m(|C_o(N)|)\) and summing over pairs incident to \(o\)
of host length greater than \(s\) proves~\eqref{eq:long-edge}.

Enlarge \(K\) so \(\tail(s/2)\le K\tail(s)\) for
all \(s\ge0\), using positivity on bounded intervals and \(\tail(0)\le M\).
Partitioning by the size intervals \(2^k\le |C|<2^{k+1}\) and applying
\eqref{eq:long-edge} with \(m=2^k\) and \(s=r/2^{k+1}\) gives
\[
 \begin{aligned}
 \PP\bigl(\operatorname{rad}_H C>r, |C|<\infty\bigr)
 &\le \sum_{k\ge0}\PP(E_{2^k,r/2^{k+1}})\\
 &\le 2\beta\tail(r)\sum_{k\ge0}K^{k+1}\EE f_{2^k}(|C|).
 \end{aligned}
\]
The series is finite by \eqref{eq:finite-tail} at full range and
\eqref{eq:iso-growth}, which give a stretched-exponential bound on
the finite-cluster tail. This proves the upper bound.
\end{proof}
\section{Transferring the finite-size criterion}\label{sec:locality}
We prove the supercritical part of Theorem~\ref{thm:locality} with a
uniform estimate on the finite clusters. Fix a compact interval
\([\beta_-,\beta_+]\subset(\beta_{\mathsf{c}},\infty)\). We will find a cutoff \(R_*\)
and constants \(\zeta,A_0,c_0>0\) such that, for all sufficiently large
\(i\), all \(R_*\le R\le\infty\), \(\beta\in[\beta_-,\beta_+]\) and \(n\ge1\),
\begin{equation}\label{eq:uniform-local}
 \theta_{i,R}(\beta)\ge\zeta,\qquad
 \PP_{i,R,\beta}(n\le |C_{o_i}|<\infty)\le A_0 e^{-c_0 I_{G_i}(n)} .
\end{equation}
Here \(G_i\) is the connected skeleton constructed below. The constants
depend on the limit and the interval. This step uses local convergence
without a tail condition.

\subsection{One cutoff on all sufficiently late hosts}\label{sec:direct-transfer}
\begin{proof}[Proof of Theorem~\ref{thm:locality}\textup{\ref{it:locality-cutoff}}]
In the limit, we choose a positive-rate path from the root to each host
neighbour as in Section~\ref{sec:contacts}. Let \(L\) be their maximum
number of edges, \(R_G\) their maximum host edge length, and \(\Jlow>0\)
half their minimum rate. All paths lie in a fixed host ball. Their
copies in each sufficiently late host have rates at least \(\Jlow\). On
that host, we take \(G_i\) to contain every pair of host length at most
\(R_G\) and rate at least \(\Jlow\). This choice is invariant under the
symmetries of the individual pair \((H_i,J_i)\). Translating the paths
replaces every host edge by at most \(L\) skeleton edges and thus
\[
 d_{G_i}\le Ld_{H_i},\qquad d_{H_i}\le R_G d_{G_i},\qquad
 \deg G_i\le\Delta
\]
with a common finite \(\Delta\) from the size of the matched host
\(R_G\)-ball. Note that these skeletons are connected and have superlinear
growth. The bounds leading to \eqref{eq:iso-growth} give
\(I_{G_i}(n)\ge c\sqrt n\) with the same \(c>0\) for all these hosts.

Fix \(\beta_{\mathsf{c}}<\beta_*<\beta_-\) and choose the intensities in Proposition~\ref{prop:start} so that
\(\beta_\infty<\beta_-\) and \(\bar\beta=\beta_+\). At \(\beta_*\) the limit has an infinite
cluster almost surely. Some host ball \(B^H_s(o)\) misses all infinite
clusters with probability less than \(\delta_*/4\). Take
\(r_*=\max(2,Ls+1)\), and then the mass \(m_*\) in
Proposition~\ref{prop:start} for the common skeleton bounds. The
matched \(s\)-ball lies in \(B^{G_i}_{r_*-1}(o_i)\) on every late host.

With \(m_*\) fixed, let \(E_K\) be the event at \(\beta_*\) that some
vertex of \(B^H_s(o)\) belongs to a cluster of at least \(m_*\) vertices
inside \(B^H_K(o)\). We write \(E_{i,K}\) for the corresponding event in
the matched window, and \(\PP_i\) for the law of the bond processes on
\(H_i\). Each hit has a finite tree witness, so \(E_K\) increases to
the full-graph event as \(K\) grows. In a fixed window the probability
depends continuously on finitely many rates. We can therefore fix
\(K\ge s\) so that
\[
 \PP(E_K)>1-\delta_*/2,\qquad
 \PP_i(E_{i,K})>1-\delta_*\text{ for all sufficiently large }i.
\]
Note that every cutoff \(R\ge R_*=\max(R_G,2K)\) retains all the tested pairs.

Next, we choose \(0<u\le1\) with
\(\beta_\infty+3u<\beta_-\), and set
\(\delta=\exp[-Cu^{-1}\log(2/u)]\), the bound in~\eqref{eq:seed}.
At every finite \(R\ge R_*\), Proposition~\ref{prop:start} with
\(\xi=\delta\) gives a common skeleton radius \(s'\) whose ball
intersects an infinite component at \(\beta_\infty\) with probability at least
\(1-\delta\). Since this ball has at most \((1+\Delta)^{s'}\) sites,
the first bound in~\eqref{eq:uniform-local} follows with
\(\zeta=(1-\delta)/(1+\Delta)^{s'}\) by monotonicity. The ball also
intersects an infinite component with probability at least \(1-\delta\)
at \(\beta_0=\beta-3u\). Apply
Lemma~\ref{lem:finite-tail} with \(r=\max(2,s'+1)\). By the degree bound,
every radius-\(r\) ball in \(G_i\) has at most \((1+\Delta)^r\) vertices, so
the coefficient in the lemma is bounded away from zero uniformly in
\(i,R,\beta\). This proves the second inequality
of \eqref{eq:uniform-local} at finite range. At full range, monotonicity
gives \(\theta_i(\beta)\ge\zeta\), and the bound on finite clusters follows by
the same finite-tree and Fatou argument as in Section~\ref{sec:convergence}.

For each finite \(\beta>\beta_{\mathsf{c}}\), choose the interval to contain \(\beta\).
Taking \(R=R_*\) in~\eqref{eq:uniform-local} gives \(\theta_{i,R_*}(\beta)\ge\zeta\)
and hence \(\beta_{\mathsf{c},i}\le\beta\) for all sufficiently large \(i\).
Let \(\beta\downarrow\beta_{\mathsf{c}}\) to obtain
\(\limsup_i\beta_{\mathsf{c},i}\le\beta_{\mathsf{c}}\).
\end{proof}

\subsection{Critical intensities and percolation probabilities}\label{sec:locality-conclusion}
\begin{proof}[Proof of parts~\textup{\ref{it:locality-survival}} and~\textup{\ref{it:locality-tight}} of Theorem~\ref{thm:locality}]
We approximate survival by the event that the root cluster reaches
\(m\) vertices. At fixed cutoff this event can be checked in a finite
ball, and above criticality the uniform tail bound controls the error
from finite clusters of size at least \(m\).
For \(\beta_i\to\beta<\infty\), write \(P_{i,m}\) for the probability of
this event at \(\beta_i\) and \(P_{i,m}^{(D)}\) for its probability at
cutoff \(D\). We omit \(i\) for the limit at \(\beta\).
At fixed \(D,m\), a rooted tree witnessing success lies in the host
\((m-1)D\)-ball, so local convergence gives \(P_{i,m}^{(D)}\to P_m^{(D)}\).
Since \(P_{i,m}\ge P_{i,m}^{(D)}\) and \(P_m^{(D)}\uparrow P_m\) by finite
tree witnesses, \(\liminf_i P_{i,m}\ge P_m\). If \(\beta>\beta_{\mathsf{c}}\), choose
a compact strictly supercritical interval containing \(\beta\) and all late
\(\beta_i\). At full range, \eqref{eq:uniform-local} and \eqref{eq:iso-growth}
give, for all sufficiently large \(i\) and every \(m\ge1\),
\[
 0\le P_{i,m}-\theta_i(\beta_i)
 =\PP_i\bigl(m\le |C_{o_i}(\beta_i)|<\infty\bigr)
 \le A_0e^{-c_0c\sqrt m}.
\]
Taking the limit inferior in \(i\) and then
letting \(m\to\infty\) gives \(\liminf_i\theta_i(\beta_i)\ge\theta(\beta)\).

Now we impose~\eqref{eq:tight}. Lemma~\ref{lem:subcritical} yields
\(\liminf_i\beta_{\mathsf{c},i}\ge\beta_{\mathsf{c}}\). Given the cutoff graph, a root
cluster of fewer than \(m\) vertices can grow only if an omitted bond
touches it. By independence, we have
\[
 0\le P_{i,m}-P_{i,m}^{(D)}\le \beta_i(m-1)\tail_i(D).
\]
Taking the limit superior in \(i\) and then \(D\to\infty\) gives
\(\limsup_i P_{i,m}\le P_m\). Since \(\theta_i(\beta_i)\le P_{i,m}\) and
\(P_m\downarrow\theta(\beta)\), we get \(\limsup_i\theta_i(\beta_i)\le\theta(\beta)\).
This proves convergence when \(\beta>\beta_{\mathsf{c}}\) and whenever \(\theta(\beta)=0\).
\end{proof}

\begin{proof}[Proof of Corollary~\ref{cor:homogeneous-locality}]
Give each host edge an independent rate-one clock. At time \(\beta\) the
edges whose clocks have rung form Bernoulli bond percolation with
\(p=1-e^{-\beta}\), so \(p_{\mathsf{c}}=1-e^{-\beta_{\mathsf{c}}}\), with
\(e^{-\infty}=0\). On the underlying simple host the rate \(J(x,y)\)
for \(x\ne y\) is their original edge multiplicity (Section~\ref{sec:model}).
Rooted ball isomorphisms therefore match the rates, and \(\tail_i(1)=0\).
If \(p_{\mathsf{c}}(H)<1\), the cutset argument following the corollary
gives superlinear growth for \(H\) and every \(H_i\).
Theorem~\ref{thm:locality} then gives \(\beta_{\mathsf{c},i}\to\beta_{\mathsf{c}}\).
If \(p_{\mathsf{c}}(H)=1\), Lemma~\ref{lem:subcritical} gives
\(\beta_{\mathsf{c},i}\to\infty=\beta_{\mathsf{c}}\).
The change of parameter gives the asserted convergence in both cases.
\end{proof}

\begin{remark}[Alternative proof using homogeneous locality]\label{rem:rounding}
One can also deduce the upper bound \(\limsup_i\beta_{\mathsf{c},i}\le\beta_{\mathsf{c}}\)
from truncation and the locality theorem of Easo and Hutchcroft.
Fix \(\beta_{\mathsf{c}}<\beta_0<\beta_1<\beta<\infty\). By
Theorem~\ref{thm:truncation}, some finite cutoff \(R\) percolates at
\(\beta_0\) in the limit. Increase \(R\) if necessary to include the replacement paths.
At this range the positive limit rates have a minimum \(w_*>0\) and
take finitely many values. Choose \(0<h<(1-\beta_0/\beta_1)w_*\) so none is an
integer multiple of \(h\). Replace each retained rate \(w\) by
\(\lfloor w/h\rfloor\) parallel edges on each host. At bond parameter
\(1-e^{-\beta_1 h}\) the limit multigraph dominates the cutoff at \(\beta_0\), since
\(\beta_1 h\lfloor w/h\rfloor\ge \beta_0 w\) for its positive rates.
Multiplicities on every fixed ball eventually agree, also at zero
rates. A multigraph ball of radius \(\ell\) is determined inside a
host ball of radius \(2(\ell+1)R\), so the multigraphs converge locally.
The replacement paths persist and their translates give the metric
comparisons above, with maximum host length \(R\). Thus the multigraphs
are connected, locally finite, transitive and of superlinear growth.
Easo and Hutchcroft's locality theorem~\cite[Theorem~1.1]{eh} allows
parallel edges. It makes \(1-e^{-\beta h}>1-e^{-\beta_1 h}\) supercritical on all
sufficiently late multigraphs. Collapsing the parallel bonds gives a
law dominated by the cutoff at \(\beta\), so \(\beta_{\mathsf{c},i}\le \beta\) eventually.
The upper bound then follows as \(\beta\downarrow\beta_{\mathsf{c}}\).
\end{remark}

\section*{On the writing of this manuscript and the use of generative AI}
This research arose from a long-running project on properties of supercritical inhomogeneous long-range percolation in Euclidean space, where I hoped to develop new tools by first studying the homogeneous case. The much more general scope of this manuscript is due to \cite{derst}, which appeared in March 2026 and provides a new approach to supercritical explorations, and to a talk by Júlia Komjáthy in Frankfurt in April 2026 that made me aware of the then forthcoming work \cite{mak}. The proofs and mathematical arguments are my own. Example 1.2 was proposed by Claude and verified by me. After completing the first version, I asked Claude (Anthropic; Opus 5.5) to check the proofs. It found no errors affecting the results and made suggestions on hypotheses, presentation and simplifications, which I evaluated and mostly adopted. Most notably, the suggestions led me to drop an additional parameter in Proposition 4.1 that was controlling a lower bound for the probability that the root lies in $L_{m_*,R}(\beta_*)$. In further rounds I used Claude for formatting and citation checks. I verified all changes and take full responsibility for the contents.

\printbibliography
\end{document}